\documentclass[12pt,reqno]{amsart}

\usepackage{amsmath,amssymb,amsthm,mathtools}
\usepackage{enumitem}
\usepackage{mathrsfs}
\usepackage{xcolor}
\usepackage{aliascnt}
\definecolor{refblue}{RGB}{0,27,126}
\definecolor{citegreen}{RGB}{0,126,68}
\usepackage[
  colorlinks=true,
  linkcolor=refblue,
  citecolor=citegreen,
  urlcolor=purple,
  filecolor=purple]{hyperref}
\hypersetup{
  pdftitle={p-Harmonic maps and maximization of the second weighted eigenvalue on spheres},
  pdfauthor={Daguang Chen, Hao Liu, Denis Vinokurov},
  pdfsubject={Sharp weighted eigenvalue bounds and their equality cases}
}
\usepackage{microtype}
\usepackage{needspace}
\usepackage[a4paper,left=2.7cm,right=2.7cm,top=2.5cm,bottom=2.5cm]{geometry}
\mathtoolsset{showonlyrefs}

\numberwithin{equation}{section}

\newtheorem{theorem}{Theorem}[section]

\newaliascnt{proposition}{theorem}
\newtheorem{proposition}[proposition]{Proposition}
\aliascntresetthe{proposition}

\newaliascnt{lemma}{theorem}
\newtheorem{lemma}[lemma]{Lemma}
\aliascntresetthe{lemma}

\newaliascnt{corollary}{theorem}
\newtheorem{corollary}[corollary]{Corollary}
\aliascntresetthe{corollary}

\theoremstyle{definition}
\newaliascnt{definition}{theorem}

\aliascntresetthe{definition}
\newtheorem*{definition*}{Definition}

\newaliascnt{remark}{theorem}
\newtheorem{remark}[remark]{Remark}
\aliascntresetthe{remark}

\newenvironment{acknowledgements}{\section*{Acknowledgements}}{}

\newcommand{\R}{\mathbb{R}}
\newcommand{\Sph}{\mathbb{S}}
\newcommand{\dd}{\,\mathrm{d}}
\DeclareMathOperator{\vol}{Vol}
\DeclareMathOperator{\ind}{ind}
\DeclareMathOperator{\sech}{sech}

\title[SECOND WEIGHTED EIGENVALUE ON SPHERES]{\texorpdfstring{$p$-Harmonic maps and maximization of the second weighted eigenvalue on spheres}{p-Harmonic maps and maximization of the second weighted eigenvalue on spheres}}
\author[D. Chen]{Daguang Chen}
\author[H. Liu]{Hao Liu}
\author[D. Vinokurov]{Denis Vinokurov}
\date{}


\begin{document}
\begin{abstract}
We determine the sharp upper bound for the second weighted eigenvalue
of the round sphere of dimension $m$, with the normalization associated
with $p$-harmonic maps, for $2\le p<m<2p+3$. The maximizing weights
are induced by a smooth rotationally symmetric $p$-harmonic self-map
whose profile crosses the target equator exactly twice. We prove
uniqueness of the weights up to isometries and rescaling, and of the
maximizing map up to isometries of the domain and totally geodesic
isometric embeddings of the target. Together
with earlier results, this completes the computation of the supremum
in all subcritical dimensions $2\le p<m$.
\end{abstract}
\maketitle
\hypersetup{pdfauthor={Daguang Chen, Hao Liu, Denis Vinokurov}}

\section{Introduction}\label{sec:intro}

Let $(M,g)$ be a closed connected Riemannian manifold of dimension $m$.
Recall that the conformal eigenvalue optimization problem consists in
computing the suprema
\[
 \Lambda_k([g])\coloneqq\sup_{\tilde g\in[g]}
 \lambda_k(\tilde g)\vol_{\tilde g}(M)^{2/m},
\]
where $\lambda_k(\tilde g)$ denotes the $k$th Laplace eigenvalue of
$(M,\tilde g)$, counted with multiplicity and starting with $\lambda_0=0$.
Extremal metrics for this problem are related to $m$-harmonic maps into spheres \cite{ElSoufiIlias2008,KarpukhinMetras}. In dimension two,
these are classical harmonic maps. One way to retain the connection
with classical harmonic maps in higher dimensions, suggested in
\cite[Section~1.3.1]{KarpukhinSternHigher}, is to consider the weighted
eigenvalue problem
\[
 \Delta_g\varphi=\lambda w^2\varphi
\]
for a positive density $w^2$ and to maximize $\lambda_k(1,w^2)\int_M w^2\dd v_g$,
where $\lambda_k(1,w^2)$ is the $k$th eigenvalue of the weighted problem.
Indeed, if $\tilde g=w^2g$, then
\[
 \dd v_{\tilde g}=w^m\dd v_g,\qquad
 \int_M|\mathrm{d}h|_{\tilde g}^2\dd v_{\tilde g}
 =\int_M w^{m-2}|\mathrm{d}h|_g^2\dd v_g.
\]
Thus, the two problems coincide in dimension two, but in higher dimensions,
the conformal change also introduces a weight in the Dirichlet form.
Another motivation for the weighted problem comes from the relation
between weighted Laplace eigenvalues and Steklov eigenvalues of perforated
domains; see \cite{GirouardLagace,GirouardKarpukhinLagace} and
\cite[Section~1.3.4]{KarpukhinSternHigher}.

It is natural to interpolate between the two problems by considering
the following family of functionals, as in \cite{VinokurovPHarm}. Let $2\le p\le m$,
let $q_p=p/(p-2)$, with $q_2=\infty$, and let $\mathcal M^c(M)$ denote
the space of signed nonatomic (i.e., continuous) Radon measures on $M$. We write $\mu\gneq0$
if $\mu$ is nonnegative and nonzero. For $\alpha\in L^1(M)$ and
$\mu\in\mathcal M^c(M)$ with $\alpha\gneq0$ and $\mu\gneq0$, define
the variational eigenvalues by
\begin{equation}\label{eq:minmax}
 \lambda_k(\alpha,\mu)=\inf_{\dim W=k+1}\sup_{0\ne h\in W}
 \frac{\displaystyle\int_M\alpha|\mathrm{d}h|^2\dd v_g}
      {\displaystyle\int_M h^2\dd\mu},
\end{equation}
where the infimum is taken over subspaces $W\subset C^\infty(M)$ on
which the denominator is positive for all nonzero functions. We can
equivalently use $\operatorname{Lip}(M)$ in place of $C^\infty(M)$ by smooth
approximation and Lebesgue's dominated convergence theorem.
The eigenvalues are finite and satisfy
\[
 0=\lambda_0(\alpha,\mu)\le\lambda_1(\alpha,\mu)\le\cdots.
\]
We identify functions with measures via the volume form and consider the optimization problem
\begin{equation}\label{eq:Lambda-k-p}
 \Lambda_{k,p}(g) =\sup_{\substack{w\in L^p(M)\\w\gneq0}}\lambda_k(w^{p-2},w^p)\|w\|_{L^p(M)}^2
 =\sup_{\substack{\alpha\in L^{q_p}(M),\ \alpha\gneq0\\\mu\in L^1(M),\ \mu\gneq0}}\bar\lambda_{k,p}(\alpha,\mu),
\end{equation}
where
\begin{equation}\label{eq:norm-lambda-k-p}
  \bar\lambda_{k,p}(\alpha,\mu)=\frac{\lambda_k(\alpha,\mu)\mu(M)}{\|\alpha\|_{L^{q_p}(M)}}.
\end{equation}
Since $\lambda_k(c\alpha,d\mu)=(c/d)\lambda_k(\alpha,\mu)$ for $c,d>0$,
the two weights can be rescaled independently without changing
$\bar\lambda_{k,p}$.
The equality of the two suprema follows from \cite[Theorems~1.1, 1.4 and~1.7]{VinokurovPHarm}
for $m\ge3$ (and is immediate for $p=2$, with $w^0=1$).
These suprema are unchanged if the weights
are required to be smooth and positive. See also \cite{ColboisElSoufi} on eigenvalues with two independent weights.
Our choice of the normalization of $\bar\lambda_{k,p}$
is motivated by the correspondence between critical points of
$\bar\lambda_{k,p}$ and $p$-harmonic maps into spheres.
Recall that such maps are stationary for the $p$-energy
\begin{equation}\label{eq:p-energy}
 E_p(u)=\int_M|\mathrm{d}u|^p\dd v_g
\end{equation}
and satisfy the equation
\begin{equation}\label{eq:pharm}
 \delta_g(|\mathrm{d}u|^{p-2}\mathrm{d}u)=|\mathrm{d}u|^pu,
\end{equation}
where $\delta_g$ is the formal adjoint of $\mathrm{d}$. Thus, the components
of $u$ are weighted eigenfunctions for the pair
$(|\mathrm{d}u|^{p-2},|\mathrm{d}u|^p)$ at eigenvalue $1$. If
$\lambda_k(|\mathrm{d}u|^{p-2},|\mathrm{d}u|^p)=1$, then
the normalization gives
$\bar\lambda_{k,p}(|\mathrm{d}u|^{p-2},|\mathrm{d}u|^p)=E_p(u)^{2/p}$.
Note that $\Lambda_{k,m}(g)=\Lambda_k([g])$ since
$\lambda_k(w^{m-2},w^m)=\lambda_k(w^2g)$ for smooth positive $w$.

The measure-theoretic approach to eigenvalues goes back to
\cite{GrigoryanNetrusovYau}; its applications to conformal eigenvalue
optimization on surfaces were studied in \cite{Kokarev} and further
developed in \cite{KarpukhinStern}. In higher dimensions, the existence of maximizers for
$\Lambda_{1,2}(g)$ was established in
\cite[Theorem~1.5]{KarpukhinSternHigher} for $3\le m\le5$.
By \cite[Theorem~1.1]{Vinokurov}, for every $k\ge1$ and $m\ge3$,
$\Lambda_{k,2}(g)$ is attained by the energy density of a sphere-valued harmonic map, which is smooth for $3\le m\le6$.

These results were extended to the functionals $\Lambda_{k,p}$
for $2\le p<m$ in \cite{VinokurovPHarm}, where the existence of
maximizers induced by $p$-harmonic maps into possibly
infinite-dimensional spheres was established. If
$m\le p+2+2\sqrt{p-1}$, these maps can be taken to be $C^{1,\gamma}$
for some $\gamma\in(0,1)$ and to have image in a finite-dimensional
sphere \cite[Theorem~1.7 and Corollary~1.8]{VinokurovPHarm}.
More generally, all absolutely continuous maximizers are induced
by $p$-harmonic maps (with $\alpha=1$ if $p=2$),
see \cite[Theorem~1.1]{VinokurovPHarm}.

\smallskip
\noindent\textbf{The case $p=2$.}
Since $\alpha\le\|\alpha\|_{L^\infty}$,
monotonicity of the variational eigenvalues gives
\[
 \Lambda_{k,2}(g)
 =\sup_{\substack{w^2\in C^\infty(M)\\\ w>0}}\lambda_k(1,w^2)\int_M w^2\dd v_g
 =\sup_{\substack{\mu\in\mathcal M^c(M)\\\mu\gneq0}}\lambda_k(1,\mu)\mu(M),
\]
where the equality with the supremum over nonatomic measures follows from
\cite[Corollary~1.9]{VinokurovFirstVariation} and
\cite[Proposition~2.9]{Vinokurov}. The quantities $\Lambda_{k,2}(g)$ can also be
viewed as suprema of the integral of a Schr\"odinger potential under a
constraint on its spectral index. Indeed, for $m\ge3$, as a consequence
of \cite{GrigoryanNadirashviliSire} (see
\cite[Proposition~4.1]{KarpukhinSternHigher}), one has
\[
 \Lambda_{k,2}(g)=\sup_{\substack{V\in L^\infty(M)\\\ind(\Delta_g-V)\le k}}
 \int_M V\dd v_g,
\]
where $\ind(\Delta_g-V)$ denotes the number of negative eigenvalues of the
Schr\"odinger operator, counted with multiplicity. In particular,
allowing potentials of arbitrary sign does not increase the supremum.

See also \cite[Section~1.2]{VinokurovFirstVariation} for a shorter proof
of the existence of maximizers for $\Lambda_{k,2}(g)$ and \cite[Theorem~1.1]{VinokurovFirstVariation} for the
regularity of all maximizing nonatomic measures.

\smallskip
\noindent\textbf{The round sphere.}
We now consider $(\Sph^m,g_{\Sph^m})$ and write
$\Lambda_{k,p}(\Sph^m)=\Lambda_{k,p}(g_{\Sph^m})$ and
$\sigma_j=\vol(\Sph^j)$. Recall that, for $m=2$, the values of
$\Lambda_{1,2}(\Sph^2)$ and $\Lambda_{2,2}(\Sph^2)$ were computed in \cite{Hersch} and
\cite{Nadirashvili}, respectively, and that $\Lambda_{k,2}(\Sph^2)=8\pi k$ for
all $k\ge1$ \cite{KNPP}. In higher dimensions, the first conformal
supremum was computed in \cite{ElSoufiIlias}. More generally, by
\cite[Theorem~1.10 and Corollary~1.11]{VinokurovPHarm},
\begin{equation}\label{eq:first-weighted}
 \Lambda_{1,p}(\Sph^m)=m\sigma_m^{2/p},\qquad 2\le p\le m.
\end{equation}
For $p<m$, the constant weights are the only maximizers up to rescaling,
corresponding to the identity map (see also
\cite[Corollary~6.3]{ColboisElSoufi} and
\cite[Theorem~1.6]{KarpukhinSternHigher} for $p=2$).
An upper bound for the second eigenvalue in the round conformal class was obtained for odd $m$ in \cite{GNP} and
extended to all dimensions in \cite{Petrides}. The sharp formula
$\Lambda_2([g_{\Sph^m}])=m(2\sigma_m)^{2/m}$ was proved in \cite{Kim}.

For $p<m$, consider the equator map
\[
 u_\odot:(\theta\,\sin r,\cos r)\longmapsto\theta,
 \qquad 0<r<\pi,\quad\theta\in\Sph^{m-1}.
\]
It belongs to $W^{1,p}(\Sph^m,\Sph^{m-1})$ and is weakly $p$-harmonic.
By \cite[Theorem~1.12]{VinokurovPHarm},
\begin{equation}\label{eq:equator-known}
 \Lambda_{2,p}(\Sph^m)\le E_p(u_\odot)^{2/p}
 =(m-1)\left(\sigma_{m-1}\sqrt{\pi}\,
 \frac{\Gamma((m-p)/2)}{\Gamma((m-p+1)/2)}\right)^{2/p},
\end{equation}
with equality precisely when $m\ge2p+3 \Leftrightarrow m\ge\lceil2p\rceil+3$. For integer $p$,
this simplifies to
\(
 E_p(u_\odot)^{2/p}=(m-1)
 \left(\frac{\sigma_{m-1}\sigma_{m-p}}{\sigma_{m-p-1}}\right)^{2/p}.
\)
In particular, $\Lambda_{2,2}(\Sph^m)=\frac{(m-1)^2}{m-2}\sigma_m$
for $m\ge7$,
whereas the equator map has infinite spectral index in dimensions
$3\le m\le6$; see \cite[Theorems~1.6 and~1.8, Remark~1.7]{Vinokurov}.
This leads to the question of identifying the maximizing harmonic maps
in these dimensions \cite[Question~1.9]{Vinokurov} and, more generally,
the maximizing $p$-harmonic maps when $p<m<2p+3$.

In the present paper, we answer this question for every $2\le p<m<2p+3$.
The maximizing map is a rotationally symmetric $p$-harmonic self-map
of $\Sph^m$, obtained by reflecting a solution of the Neumann problem
on a hemisphere. For $p=2$, it is the second map in the Bizo\'n--Chmaj
family \cite{BizonThreeSpheres,BizonChmaj}; see also
\cite{CorletteWald} for a Morse-theoretic construction of rotationally
symmetric harmonic maps. By \cite[Theorem~1.1]{BrandingSiffert},
there exist infinitely many rotationally symmetric $p$-harmonic
self-maps for $p<m<p+2+2\sqrt p$.
For $2\le p<m$, we show that the Neumann problem defining our map
admits a regular solution precisely when $m<2p+3$, and that this solution
is unique (see Remark~\ref{rem:profile-threshold}).
Our choice of the maximizing map was motivated by \cite{ChenLiuYang},
where the energy density of the analogous harmonic map on a Euclidean ball realizes the sharp
isoperimetric bound for the first weighted Neumann eigenvalue in
dimensions three through six.
\subsection{Main result}
Henceforth, $g$ is the unit round metric on $\Sph^m$, $\dd v_{\Sph^m}$ is its
volume measure, and $\Delta=\delta\mathrm{d}$. Suppose that
$2\le p<m<2p+3$. Write points of $\Sph^m$ in polar
coordinates $(\theta\sin r,\cos r)$ about the north pole, where
$0\le r\le\pi$ and $\theta\in\Sph^{m-1}$. The map
$u_{2}:\Sph^m\to\Sph^m$ in the statement of our main theorem is given by
\begin{equation}\label{eq:candidate-definition}
 \begin{aligned}
 u_{2}(r,\theta)&=(\theta \sin f_{2}(r),\cos f_{2}(r)),\\
 f_{2}(r)&=f(\min\{r,\pi-r\}),
 \end{aligned}
\end{equation}
where $f:[0,\pi/2]\to\R$ is the unique regular solution of the
boundary value problem
\begin{equation}\label{eq:profile}
 \left\{
 \begin{aligned}
 &\bigl((\sin^{m-1}r)\,w_{f}^{p-2} f'\bigr)'
  =(m-1)(\sin^{m-3}r)\,w_{f}^{p-2}\sin f\cos f,\\
 &f(0)=0,\qquad f'(\pi/2)=0,\\
 &f'(r)>0\quad\text{for }0<r<\pi/2,\qquad \pi/2<f(\pi/2)<\pi,
 \end{aligned}
 \right.
\end{equation}
with $w_{f}=\sqrt{(f')^2+(m-1)\sin^2f/\sin^2r}$. Here, regularity at the north pole
means that $f(r)/r$ extends smoothly and evenly across $0$. The existence
and uniqueness of the profile follow from Lemma~\ref{lem:profiles} and
Proposition~\ref{prop:profile-range}. The subscript $2$ refers to the
number of crossings of the
target equator by the profile $f_{2}$, following the convention
of \cite[Sections~2--3]{BizonChmaj}.

\begin{theorem}\label{thm:main}
Let $2\le p<m<2p+3$. Then
\begin{equation}\label{eq:mainvalue}
 \Lambda_{2,p}(\Sph^m)=E_p(u_{2})^{2/p}.
\end{equation}
Moreover, for every $\alpha\in L^{q_p}(\Sph^m)$ and
$\mu\in\mathcal M^c(\Sph^m)$ with $\alpha\gneq0$ and $\mu\gneq0$,
\begin{equation}\label{eq:mainbound}
 \bar\lambda_{2,p}(\alpha,\mu)\le E_p(u_{2})^{2/p}.
\end{equation}
Up to an isometry of $\Sph^m$, equality holds precisely for pairs
whose first and second weights are proportional to $|\mathrm{d}u_{2}|^{p-2}$
and $|\mathrm{d}u_{2}|^p$, respectively.

Furthermore, the smooth nonconstant
$p$-harmonic maps $u:\Sph^m\to\Sph^N$ satisfying
$\lambda_2(|\mathrm{d}u|^{p-2},|\mathrm{d}u|^p)=1$ and $E_p(u)=E_p(u_{2})$ coincide with
$u_{2}$ up to isometries of the domain and linear isometric embeddings
of the target sphere.
\end{theorem}

In view of \eqref{eq:first-weighted} and \eqref{eq:strict-lower},
Theorem~\ref{thm:main} implies that
\[
 \Lambda_{1,p}(\Sph^m)=m\sigma_m^{2/p}
 <\Lambda_{2,p}(\Sph^m)<E_p(u_\odot)^{2/p}.
\]
Combining the theorem with \cite[Theorem~1.12]{VinokurovPHarm}
gives the following classification.

\begin{corollary}\label{cor:complete}
For every $2\le p<m$, we have
\[
 \Lambda_{2,p}(\Sph^m)=
 \begin{cases}
 E_p(u_2)^{2/p},&m<2p+3,\\
 E_p(u_\odot)^{2/p},&m\ge2p+3.
 \end{cases}
\]
In each case, the maximizing pair is unique up to isometries and
independent rescaling of the weights, and is induced by the corresponding
$p$-harmonic map.
\end{corollary}

\begin{remark}\label{rem:profile-threshold}
Let $2\le p<m$. By Lemma~\ref{lem:profiles} and
Proposition~\ref{prop:profile-range}, we obtain the following results for the
analogue of problem \eqref{eq:profile} on a spherical
cap of radius $R\in(0,\pi)$, see \eqref{eq:cap-profile}.
The regular solution is unique whenever it exists.
\begin{enumerate}[label=\textup{(\roman*)},leftmargin=*]
 \item If $m<p+2+2\sqrt p$, then the problem admits a solution
 for every $R\in(0,\pi)$.
 \item If $p+2+2\sqrt p\le m<2p+3$, then there exists
 $R_\infty\in(0,\pi/2)$ such that the problem admits a solution
 if and only if $R>R_\infty$. In particular, it still admits
 a solution on the hemisphere.
 \item If $m\ge2p+3$, then the problem admits no solution
 for $R\le\pi/2$.
\end{enumerate}

In case~(ii), we thus obtain the map $u_2$ beyond the range of
\cite[Theorem~1.1]{BrandingSiffert}. Note that the nonexistence statement in
\cite[Theorem~1.2]{BrandingSiffert} for $m>p+2+2\sqrt p$
concerns solutions analogous to those constructed in the proof of
Theorem~1.1 in the same paper. In our notation, these profiles satisfy
$h(\pi-r)=\pi-h(r)$, whereas $f_2(\pi-r)=f_2(r)$.
The latter symmetry implies that $u_2$ has degree zero.
\end{remark}

\subsection{Outline of the proof}
The idea of using a topological argument to choose test functions
from a given family goes back to
\cite{Hersch} and was extended to the second eigenvalue via cap folding in
\cite{Nadirashvili}; see also \cite{GNP,Petrides,Kim}. In the range
$p\le m-1$, the topological part of our argument is essentially the same
as in \cite{Petrides}. The new idea is to construct the test maps by gluing
rotationally symmetric maps on complementary caps instead of folding the sphere onto a cap. In
the conformal problem on $\Sph^m$, one estimates the conformally invariant $m$-energy. Here, we need a sharp
estimate for the $p$-energy.

Given weights $(\alpha,\mu)$, suppose that $\lambda=\lambda_2(\alpha,\mu)>0$.
By \cite[Propositions~2.35 and~2.39]{VinokurovPHarm}, the identity map
on smooth functions extends continuously from $W^{1,p}(\Sph^m)$ to
$L^2(\mu)$, and there exists $\varphi\in L^2(\mu)$ such that
\[
 \lambda\int_{\Sph^m}h^2\dd\mu\le
 \int_{\Sph^m}\alpha|\mathrm{d}h|^2\dd v_{\Sph^m}
\]
for every $h\in W^{1,p}(\Sph^m)$ orthogonal to $1$ and $\varphi$ in $L^2(\mu)$.
Thus, we look for a sphere-valued map $\Psi\in W^{1,p}$ satisfying
\begin{equation}\label{eq:orthogonality}
 \int_{\Sph^m}\Psi\dd\mu=0,\qquad
 \int_{\Sph^m}\varphi\Psi\dd\mu=0.
\end{equation}
Summing the above inequalities for the components of $\Psi$ and applying
H\"older's inequality, we obtain
$\bar\lambda_{2,p}(\alpha,\mu)\le E_p(\Psi)^{2/p}$.

In both ranges of $p$, Lemma~\ref{lem:profiles} is the main tool in the
construction of $\Psi$. It gives the existence and uniqueness of the
profiles of the rotationally symmetric $p$-harmonic maps $v_R$ on caps
of radius $R\in(R_\infty,\pi)$ under the conditions
\eqref{eq:cap-profile}, where $0\le R_\infty<\pi/2$ (see Proposition~\ref{prop:profile-range}).
Moreover, the boundary angle increases with the radius of the cap. We use this fact to
prove \eqref{eq:cap-sum},
\[
 E(R)+E(\pi-R)\le E_p(u_2),
\]
with equality only for $R=\pi/2$. Here, $E(R)=E_p(v_R)$ for
$R>R_\infty$ and $E(R)=E_p(u_\odot|_{B_R})$ for $R\le R_\infty$.

For $p\le m-1$, Lemma~\ref{lem:conformal-cap} gives
$E_p(T\circ v_R)\le E_p(v_R)$ for every conformal automorphism $T$
of the target sphere. This is a $p$-energy version of the conformal
variation argument in \cite[Theorem~3.1]{ElSoufi}. An axial conformal
transformation allows us to match the boundary values of the
maps before gluing. For $R\le R_\infty$, we use the equator map,
for which the same energy estimate follows from H\"older's inequality
on $\Sph^{m-1}$. Thus, we obtain a family of maps $U_{q,R}$ satisfying
\[
 E_p(T\circ U_{q,R})\le E_p(u_2).
\]
We first center the maps in this family as in
\cite{Laugesen}. We then use the degree argument of \cite[Claim~3]{Petrides}
to obtain a map satisfying both orthogonality conditions, unless the
conformally centered identity map already satisfies them.

Let us explain why we modify the construction for $m-1<p<m$.
For $p>m-1/2$, the $p$-energy of $T\circ v_R$ is unbounded
as $T$ varies. Indeed, near the boundary of the cap, the map has the local form
$(x',s)\mapsto(x',s^2)$, so concentration at scale $\varepsilon$
contributes at least $c\varepsilon^{m-1/2-p}$ to the energy.
For $m-1<p<m$, we transfer part of the conformal
transformation of the target to the domain, where the energy comparison involves
the exponent $m-p$ rather than $p$. The resulting family of maps still
satisfies the sharp energy bound and the reflection identity, but the
centering lemma no longer applies directly. We therefore use a degree
argument to impose both orthogonality conditions simultaneously.

Since the construction and the balancing argument are simpler for
$p\le m-1$, we give the proof in this range in Sections~\ref{sec:test-maps}
and~\ref{sec:mainproof}, and treat $m-1<p<m$ in Appendix~\ref{sec:near-conformal}.
In both cases, we prove sharpness by computing the spectral index of
$u_2$ in Proposition~\ref{prop:candidate}, using the Neumann problem
on the hemisphere and reflection across the equator. To prove rigidity,
we use the equality cases in the energy comparisons and the
description of the weighted eigenspace corresponding to the eigenvalue
$1$ in Corollary~\ref{cor:candidate-attains}.

\section{Neumann profiles and the candidate spectrum}\label{sec:profiles-and-spectrum}
We first determine which caps admit a Neumann profile
and study its dependence on the cap radius. We then compute the
spectral index and the weighted eigenspace of the reflected map $u_{2}$.

\subsection{First-peak Neumann profiles}\label{sec:profiles}
Let $B_R$ be the cap of radius $R$ about the north pole, $r$ the
distance from the pole and $\theta\in\Sph^{m-1}$ the angular
variable. A rotationally symmetric map with profile $h$ has the
form $u_h(r,\theta)=(\theta\,\sin h(r),\cos h(r))$, with
\begin{equation}\label{eq:profile-density}
 w_h=|\mathrm{d}u_h|=\sqrt{(h')^2+(m-1)\frac{\sin^2h}{\sin^2r}}.
\end{equation}
One checks that $u_h$ satisfies \eqref{eq:pharm} if and only if $h$ satisfies
the differential equation in \eqref{eq:profile}.
We refer to this differential equation as the profile equation.
A regular profile satisfies $h(0)=0$, with $h(r)/r$ smooth and
even at $0$. When the exponent is fixed, we omit the subscript $p$ and
denote the profile on a cap of radius $R$ by $f(r;R)$ and its map by $v_R$.

\begin{lemma}\label{lem:profiles}
Let $2\le p<m$. There exists $R_\infty=R_\infty(m,p)\in[0,\pi)$
such that the profile equation has a regular solution satisfying
\begin{equation}\label{eq:cap-profile}
 \begin{gathered}
 f(0;R)=0,\qquad \partial_r f(r;R)>0\quad\text{for }0<r<R,\\
 \partial_r f(R;R)=0,\qquad \pi/2<f(R;R)<\pi
 \end{gathered}
\end{equation}
precisely for the radii $R\in(R_\infty,\pi)$.
For $R_\infty<R<\pi$ and $0\le r\le R$,
the solution is unique and depends smoothly on $(r,R)$. Writing $F(R)=f(R;R)$, we have
\begin{equation}\label{eq:cap-limits}
 \begin{gathered}
 F'(R)>0,\qquad \lim_{R\to\pi}F(R)=\pi,\\
 f(\,\cdot\,;R)\to\operatorname{id}\quad\text{in }C^1([0,b])
 \text{ as }R\to\pi,\qquad 0<b<\pi.
 \end{gathered}
\end{equation}
If $R_\infty>0$, then, for every $0<\delta<R_\infty$,
\begin{equation}\label{eq:equator-limit}
 \lim_{R\downarrow R_\infty}
 \|f(\,\cdot\,;R)-\pi/2\|_{C^1([\delta,R])}=0.
\end{equation}
\end{lemma}

\begin{proof}
For $a>0$, let $h_a$ be the regular solution of the differential
equation in \eqref{eq:profile} with $h_a(0)=0$ and $h_a'(0)=a$.
For each $a>0$ for which $h_a'$ has a first zero $R(a)\in(0,\pi)$,
set $M(a)=h_a(R(a))$ and let $S$ consist of those $a$ with
$\pi/2<M(a)<\pi$.

\par\smallskip\noindent\textbf{Step 1. Regular solutions at the pole.}
Substituting $y=h_a/r$ and $z=h_a'-y$ into the differential
equation in \eqref{eq:profile} gives the system
\[
 ry'=z,\qquad rz'=G(r^2,y,z),
\]
where $G$ is analytic near $(0,a,0)$
and $G(0,y,z)=-mz+O(z^2)$. Setting $z=rv$, we obtain
\[
 y'=v,\qquad rv'=-(m+1)v+rH(r,y,v),
\]
with $H$ analytic. With the initial data $y(0)=a$, $v(0)=0$, this is
equivalent to the system of integral equations
\[
 y(r)=a+r\int_0^1 v(rt)\dd t,\qquad
 v(r)=r\int_0^1 t^{m+1}H(rt,y(rt),v(rt))\dd t.
\]
Since both integral terms come with a factor of $r$, the right-hand
side is a contraction on a small closed ball about $(a,0)$ in the
space of continuous functions on a sufficiently small interval about
zero. The same argument on a small complex disk, with $a$ varying
near any fixed positive value, gives analytic dependence on $(r,a)$
(cf. \cite[Proposition~1]{BFM}).
By the invariance of the system in $(y,z)$ under $r\mapsto-r$
and uniqueness, $y$ and $z$ are even in $r$, and hence
\begin{equation}\label{eq:shooting-expansion}
 h_a(r)=ar+O(r^3),\qquad
 \omega_a(r):=\partial_a h_a(r)=r+O(r^3).
\end{equation}
The error estimates are locally uniform
in $a>0$ even after differentiation. On compact subintervals of
$(0,\pi)$, the solution can be continued while $h_a$ stays in a
compact subset of $(0,\pi)$, since $|h_a''|\le C(1+|h_a'|)$ there.

It will be convenient to use the coordinate $t=\log\tan(r/2)$, with dots denoting
differentiation with respect to $t$, and write
$D_h^2:=\dot h^2+(m-1)\sin^2h=w_h^2\sin^2 r$,
$s(t):=\cosh^{p-m}t$.
In this coordinate, the profile equation takes the form
\begin{equation}\label{eq:cylinder-profile}
 -\frac{\mathrm{d}}{\mathrm{d}t}(sD_h^{p-2}\dot h)
 +sD_h^{p-2}(m-1)\sin h\cos h=0.
\end{equation}
Set
\begin{equation}\label{eq:H-f}
  \mathcal H_h=D_h^{p-2}\bigl((p-1)\dot h^2-(m-1)\sin^2h\bigr).
\end{equation}
By \cite[Lemma~2.1]{BrandingSiffert},
\begin{equation}\label{eq:profile-lyapunov}
 \dot{\mathcal H}_h
 =p(m-p)\tanh t\, D_h^{p-2}\dot h^2.
\end{equation}

Consider now any regular profile with $h'(r)>0$ for sufficiently small $r>0$.
We claim that the initial derivative is nonzero. Indeed, $\mathcal H_h\to0$ as $t\to-\infty$ and,
by \eqref{eq:profile-lyapunov}, $\mathcal H_h<0$ for sufficiently
negative $t$. Hence,
\[
 \frac{\dot h}{h}\le\sqrt{\frac{m-1}{p-1}}=:c.
\]
Integrating this inequality, we obtain $h(r)\ge Cr^c$ near the pole.
Thus, $h$ cannot vanish to infinite order there. If its first
nonzero Taylor term is $Ar^\ell$, comparison of the leading terms
in the profile equation gives
\[
 \ell\bigl(m-1+(\ell-1)(p-1)\bigr)=m-1.
\]
Hence, $\ell=1$ and $h'(0)>0$.

\par\smallskip\noindent\textbf{Step 2. Monotonicity.}
Fix $a\in S$ and set $h=h_a$, $R=R(a)$ and $\omega=\omega_a$.
Since $h''(R)=(m-1)\sin h(R)\cos h(R)/\sin^2R<0$, the set $S$ is
open and $R(a)$ and $M(a)$ are smooth on $S$.
On $H^1(B_R)$, consider the quadratic form
\begin{equation}\label{eq:cap-spectral-form}
 \mathfrak{q}[\varphi]=
 \int_{B_R}w_h^{p-2}|\mathrm{d}\varphi|^2\dd v_{\Sph^m}
 -\int_{B_R}w_h^p\varphi^2\dd v_{\Sph^m}.
\end{equation}
Since $u_h$ is $p$-harmonic and $h'(R)=0$, the functions $\cos h$ and
$\theta_i\sin h$, $i=1,\ldots,m$, belong to the kernel of
$\mathfrak q$ with Neumann boundary conditions.
Since $w_h$ is smooth and positive up to the boundary, we may apply
the Sturm oscillation theorem after separation of variables
\cite[Theorem~2.1]{GST1996}. Since $\cos h$ has exactly one zero in
$(0,R)$, the restriction of $\mathfrak q$ to radial functions has
index one and kernel spanned by $\cos h$. Since $\sin h>0$ on $(0,R]$,
the restriction to functions of the form $\sum_{i=1}^m\psi_i(r)\theta_i$
is nonnegative, with kernel spanned by $\theta_i\sin h$, $i=1,\ldots,m$.

The second variation of $E_p/p$ in the radial tangent direction
$v=\eta(\theta \cos h,-\sin h)$ is
\begin{equation}\label{eq:radial-jacobi}
 J[\eta]=\sum_{i=1}^{m+1}\mathfrak{q}[v_i]+(p-2)\int_{B_R}
 w_h^{p-4}\langle\mathrm{d}u_h,\mathrm{d}v\rangle^2\dd v_{\Sph^m}.
\end{equation}
Here, $\eta$ is radial and $v\in H^1(B_R,\R^{m+1})$.
Since $\mathfrak q[1]<0$, the form $\mathfrak q$ is nonnegative on radial functions
orthogonal to $1$ with respect to $w_h^p\dd v_{\Sph^m}$. Thus,
\begin{equation}\label{eq:radial-positive}
 J[\eta]>0\quad\text{if }\eta\ne0\text{ and }
 \int_{B_R}w_h^p\eta\sin h\dd v_{\Sph^m}=0.
\end{equation}
Indeed, if $J[\eta]=0$ under the orthogonality condition above, then
$\eta\cos h=c\sin h$ for some constant $c$.
At the point where $h=\pi/2$, we obtain $c=0$, and hence $\eta=0$.

Set $T=\log\tan(R/2)$ and $\mathcal F(t,h,\dot h)=sD_h^p/p$, so that
\[
 E_p(u_h)/p=\sigma_{m-1}\int_{-\infty}^T\mathcal F(t,h,\dot h)\dd t.
\]
Writing
\[
 P=\mathcal F_{\dot h\dot h}=sD_h^{p-2}(1+(p-2)\dot h^2/D_h^2),
 \qquad B=\mathcal F_{h\dot h},
\]
we see that the linearization $L$ of \eqref{eq:cylinder-profile} is
given by
\[
 L\eta=-\frac{\mathrm{d}}{\mathrm{d}t}(P\dot\eta)
 +(\mathcal F_{hh}-\dot B)\eta.
\]
Integrating by parts in the second variation gives, for regular
variations $\eta$,
\[
 \frac{J[\eta]}{\sigma_{m-1}}
 =\int_{-\infty}^T\eta L\eta\dd t
 +\left[P\eta\dot\eta+B\eta^2\right]_{-\infty}^T.
\]
By \eqref{eq:shooting-expansion}, $P,B=O(r^{m-2})$ near the pole,
so the boundary term at $-\infty$ vanishes for regular variations
$\eta$, for which $\eta,\dot\eta=O(r)$. Since $\mathcal F$ is even in
$\dot h$ and $\dot h(T)=0$, we have $B(T)=0$.
Differentiating \eqref{eq:cylinder-profile} with respect to $a$
and $t$, respectively, yields
\begin{equation}\label{eq:shooting-jacobi}
 L\omega=0,\qquad
 L\dot h=-(m-p)\sech^2t\,sD_h^{p-2}\dot h.
\end{equation}
By Green's formula and \eqref{eq:shooting-expansion},
\[
 \int_{-\infty}^T\omega L\dot h\dd t
 =-\left.P\ddot h\,\omega\right|_{t=T}.
\]
If $\omega>0$ on $(0,R)$, then the left-hand side is negative by
\eqref{eq:shooting-jacobi}, whereas the right-hand side is nonnegative
since $\ddot h<0$ at $R$. Thus, $\omega$ has a zero in $(0,R)$.

Let $\eta_1,\eta_2$ be the restrictions of $\omega$ to its first two
nodal intervals in $(0,R)$, extended by zero. The corresponding
tangent fields belong to $H^1$, by \eqref{eq:shooting-expansion} at the
pole and since $\omega$ vanishes at the interior endpoints. We have
$J[\eta_1,\eta_2]=0$ since the intervals are disjoint. Since $L\omega=0$,
integration by parts on the first nodal interval gives $J[\eta_1]=0$.
If $J[\eta_2]\le0$, then $J$
is nonpositive on the two-dimensional space spanned by $\eta_1,\eta_2$,
which contradicts \eqref{eq:radial-positive}. Thus, $J[\eta_2]>0$.
A second zero in $(0,R]$ would give $J[\eta_2]=0$ by the
same integration by parts. Thus, $\omega(R)<0$ and
$0<J[\eta_2]=\sigma_{m-1}P\omega\dot\omega|_{t=T}$.
Hence, $\omega'(R)<0$. Differentiating $h_a'(R(a))=0$ and
$M(a)=h_a(R(a))$ with respect to $a$ gives
\begin{equation}\label{prof:eq:shooting-derivatives}
 R'(a)=-\frac{\omega_a'(R(a))}{h_a''(R(a))}<0,\qquad
 M'(a)=\omega_a(R(a))<0.
\end{equation}

\par\smallskip\noindent\textbf{Step 3. Proof of $S=(1,\infty)$.}
Suppose that a component of $S$ has a finite upper endpoint $a^*$.
By \eqref{prof:eq:shooting-derivatives} and \eqref{eq:shooting-expansion},
$R(a)$ and $M(a)$ have limits $R^*\in(0,\pi)$ and $M^*\in[\pi/2,\pi)$
as $a\uparrow a^*$. By continuous dependence and continuation, $h_{a^*}$
is nondecreasing on $[0,R^*]$, with $h_{a^*}(R^*)=M^*$ and $h_{a^*}'(R^*)=0$.
At an interior zero of $h_{a^*}'$, we would have $h_{a^*}''=0$ and
hence $h_{a^*}=\pi/2$ by \eqref{eq:profile}. Uniqueness for the initial
data $(\pi/2,0)$ excludes both this possibility and $M^*=\pi/2$.
Thus, $a^*\in S$, a contradiction. Since $h_1(r)=r$, it remains to
show that $(1,1+\varepsilon)\subset S$ for some $\varepsilon>0$.

Linearizing \eqref{eq:profile} at $h_1(r)=r$, we obtain
\[
 -\omega_1''-(m-1)\cot r\,\omega_1'
 +\frac{m-1}{\sin^2r}\omega_1=\nu\omega_1,\qquad
 \nu=\frac{2m(m-1)}{m+p-2}.
\]
Thus, $u(r,\theta)=\theta_1\omega_1(r)$ satisfies $\Delta u=\nu u$ away
from the south pole. Since $2\le p<m$, we have $m<\nu<2(m+1)$.
By odd reflection, $m$ and $2(m+1)$ are the first two Dirichlet
eigenvalues of the hemisphere $\Omega=\{X\in\Sph^m:X_1>0\}$.

If $\omega_1$ had no interior zero, then $u>0$ in $\Omega$.
Testing against $\zeta^2/u$ for $\zeta\in C_0^\infty(\Omega)$ would give
$\nu\|\zeta\|_{L^2}^2\le\|\mathrm{d}\zeta\|_{L^2}^2$, contradicting $\nu>m$.
If $\omega_1$ had two interior zeros, the restrictions of $u$ to its
first two nodal domains in $\Omega$, extended by zero, would span a
two-dimensional subspace of $H^1_0(\Omega)$ with Rayleigh quotient
$\nu<2(m+1)$, again a contradiction.
Thus, $\omega_1$ has exactly one interior zero. Moreover, $\omega_1$
is unbounded near $\pi$, since otherwise the singularity of the bounded
solution $u$ at the south pole would be removable and $\nu$ would
be a Laplace eigenvalue on $\Sph^m$. Since $\omega_1$ is negative
after its first zero, we can choose $r_*>3\pi/4$ with
$\omega_1(r_*),\omega_1'(r_*)<0$.

For $a>1$ sufficiently close to one, smooth dependence gives
$h_a'>0$ on $[0,r_*]$ and
\[
 3\pi/4<h_a(r_*)<r_*,\qquad 0<h_a'(r_*)<1.
\]
The inequalities $h_a<r$ and $h_a'<1$ persist beyond $r_*$
as long as $h_a'>0$. Indeed, at the first point where $h_a'=1$, we
would have $3\pi/4<h_a<r<\pi$. At such a point, writing $h=h_a$ and
using $h'=1$ in the profile equation, we obtain
\[
 \left(1+\frac{p-2}{w_h^2}\right)h''
 =(m-1)\left(
 \frac{\sin h\cos h}{\sin^2r}-\cot r
 -\frac{p-2}{w_h^2}\frac{\sin^2 h}{\sin^2r}
 (\cot h-\cot r)\right)<0,
\]
where the inequality follows from
$\sin h\cos h<\sin r\cos r$ and $\cot h>\cot r$. This is a
contradiction.
If $h_a'>0$ on $(r_*,\pi)$, then $h_a(r)\to H$ as $r\to\pi$,
where $3\pi/4<H\le\pi-(r_*-h_a(r_*))<\pi$. Moreover,
$\dot h_a=\sin r\,h_a'\to0$, whereas \eqref{eq:cylinder-profile}
would imply $\ddot h_a\to(m-1)\sin H\cos H<0$, a contradiction.
Thus, $(1,1+\varepsilon)\subset S$ for some $\varepsilon>0$,
which gives $S=(1,\infty)$.

\par\smallskip\noindent\textbf{Step 4. The limiting radii.}
As $a\downarrow1$, smooth dependence implies that $R(a)\to\pi$ and
$h_a\to\operatorname{id}$ in $C^1([0,b])$ for every $b<\pi$.
Since $h_a$ is increasing up to $R(a)$, we also have $M(a)\to\pi$.
Set
\[
 R_\infty=\lim_{a\to\infty}R(a).
\]
By \eqref{prof:eq:shooting-derivatives}, $a\mapsto R(a)$ is a
diffeomorphism from $(1,\infty)$ onto $(R_\infty,\pi)$. Step~1
therefore gives uniqueness, and $f(r;R)=h_{a(R)}(r)$ satisfies
\eqref{eq:cap-limits} since $F'(R)=M'(a(R))/R'(a(R))>0$.

Suppose $R_\infty>0$. To prove \eqref{eq:equator-limit}, we first
bound $\mathcal H_{h_a}$ away from zero. In the equation for
$h_a(\rho/a)$, the warping function is $a\sin(\rho/a)$, analytic in
$a^{-2}$ down to $a^{-2}=0$, and the initial slope is one.
Arguing as in Step~1, we obtain, uniformly for $a\ge1$ and small $\rho$,
\[
 h_a(\rho/a)=\rho+O(\rho^3),\qquad
 \sin(\rho/a)h_a'(\rho/a)=\rho+O(\rho^3).
\]
At $r=\rho/a$, we obtain
$\mathcal H_{h_a}=(p-m)m^{(p-2)/2}\rho^p+O(\rho^{p+2})$.
Fixing $\rho>0$ small and using \eqref{eq:profile-lyapunov}, we obtain
\[
 -(m-1)^{p/2}\sin^p h_a\le\mathcal H_{h_a}\le-c_0<0
 \quad\text{for }\rho/a\le r\le\min\{R(a),\pi/2\}
\]
for all large $a$. The lower bound follows by minimizing
\eqref{eq:H-f} in $\dot h_a^2$.

Fix $0<b<\min\{R_\infty,\pi/2\}$. On $[\rho/a,b]$, the functions
$h_a$ stay in a fixed compact subinterval of $(0,\pi)$, and
$\dot h_a$ and $\ddot h_a$ are uniformly bounded by
\eqref{eq:H-f} and \eqref{eq:cylinder-profile}. Hence, for every sequence
$a\to\infty$, a subsequence of the profiles converges in $C^1_{\rm loc}((0,b])$
to a nondecreasing solution $h$. As $t\to-\infty$, $h$ has a limit
$\ell\in(0,\pi)$ and $\dot h\to0$, since $\dot h$ is integrable and
uniformly continuous. Equation~\eqref{eq:cylinder-profile} now gives
$\ddot h\to(m-1)\sin\ell\cos\ell$, so $\ell=\pi/2$.
Thus, $\mathcal H_h$ tends to its minimum $-(m-1)^{p/2}$ at $-\infty$
and is nonincreasing up to $b$. It follows that $h\equiv\pi/2$.
This identifies every subsequential limit. Continuous dependence
on the Cauchy data at $b$ extends the convergence up to any fixed
radius in $(R_\infty,\pi)$, continuing $h_a$ past its first maximum
if necessary. This proves \eqref{eq:equator-limit}.
\end{proof}

\subsection{Conformal transformations of the target}\label{sec:cap-comparison}
For $b\in\mathbb B^{m+1}$, consider the M\"obius transformation
$T_b\colon\mathbb S^m\to\mathbb S^m$ given by
\begin{equation}\label{eq:mobius}
 T_b(y)=b+\frac{1-|b|^2}{|y+b|^2}(y+b).
\end{equation}
We have $T_0=\mathrm{id}$ and $T_b^{-1}=T_{-b}$.
Every conformal automorphism of $\mathbb S^m$ is a composition
of such a transformation and an isometry.
For $|a|=1$, substituting $b=\tanh(t/2)a$ into the formula for $T_b$, we
obtain the flow of the vector field $Y_a(y)=a-(a\cdot y)y$ and its
pullback metric,
\begin{equation}\label{eq:flow-factor}
 \begin{aligned}
 \gamma_t^a&=T_{\tanh(t/2)a},\\
 (\gamma_t^a)^*g_{\Sph^m}
 &=\frac{g_{\Sph^m}}{\bigl(\cosh t+(a\cdot y)\sinh t\bigr)^2}.
 \end{aligned}
\end{equation}

\begin{lemma}\label{lem:conformal-cap}
Let $2\le p<m$ and $R_\infty<R<\pi$. For the cap map $v_R$,
\begin{equation}\label{eq:conformal-cap}
 E_p(T\circ v_R)\le E_p(v_R)
\end{equation}
in either of the following cases:
\begin{enumerate}[label=\textup{(\roman*)},leftmargin=*]
 \item\label{it:conformal-cap-all} $2\le p\le m-1$ and $T$ is any conformal automorphism of $\Sph^m$;
 \item\label{it:conformal-cap-axial} $m-1<p<m$ and $T=Q\circ\gamma_\tau^a$, where $Q$ is an
 isometry of $\Sph^m$, $\tau\ge0$, and $a$ is the center of the target cap or its antipode.
\end{enumerate}
In both cases, equality holds exactly when $T$ is an isometry.
\end{lemma}
\begin{proof}
Write $\phi(r)=f(r;R)$ and use the coordinate $t=\log\tan(r/2)$.
By \eqref{eq:profile-lyapunov}, $\mathcal H_\phi$ decreases for $t<0$
and increases for $t>0$ as long as $r<R$. It tends to zero at the pole
and is negative at $r=R$ by the Neumann condition. Thus,
$\mathcal H_\phi<0$ on $(0,R)$, i.e.,
\begin{equation}\label{eq:profile-bound}
 (p-1)(\phi')^2<(m-1)\frac{\sin^2\phi}{\sin^2r}.
\end{equation}
The singular values of $\mathrm{d}v_R$ are $\phi'$ in the radial
direction and $\sin\phi/\sin r$ in the angular directions. By
\eqref{eq:profile-bound}, we have
\begin{equation}\label{eq:target-positive}
 p|(\mathrm{d}v_R)^*\xi|^2<|\mathrm{d}v_R|^2|\xi|^2
\end{equation}
for every nonzero radial vector $\xi$ at $v_R(r,\theta)$, $0<r<R$.
If $p\le m-1$, the same holds for all nonzero tangent vectors since
$p\sin^2\phi/\sin^2r<|\mathrm{d}v_R|^2$.

Arguing as in
\cite[Theorem~3.1 and Lemma~3.4]{ElSoufi}, we set $z=a\cdot v_R$ and
$D_\tau=\cosh\tau+z\sinh\tau$. Since $v_R$ is $p$-harmonic,
$\delta(|\mathrm{d}v_R|^{p-2}\mathrm{d}z)=|\mathrm{d}v_R|^pz$, and
$\partial_r z=0$ at $r=R$ by the Neumann condition.
Testing this equation against $D_\tau^{-p}$, we obtain
\[
 \int_{B_R}\frac{|\mathrm{d}v_R|^pz}{D_\tau^p}\dd v_{\Sph^m}
 =-p\sinh\tau\int_{B_R}\frac{|\mathrm{d}v_R|^{p-2}|\mathrm{d}z|^2}{D_\tau^{p+1}}\dd v_{\Sph^m}.
\]
By \eqref{eq:flow-factor} and $\partial_\tau D_\tau=zD_\tau+(1-z^2)\sinh\tau$,
differentiating the energy gives
\begin{equation}\label{eq:energy-decrease}
 \frac{\mathrm{d}}{\mathrm{d}\tau}E_p(\gamma_\tau^a\circ v_R)
 =-p\sinh\tau\int_{B_R}|\mathrm{d}v_R|^{p-2}
 \frac{|\mathrm{d}v_R|^2(1-z^2)-p|\mathrm{d}z|^2}{D_\tau^{p+1}}\dd v_{\Sph^m}.
\end{equation}
Taking $\xi=a-zv_R$ in \eqref{eq:target-positive}, we see that the
numerator in \eqref{eq:energy-decrease} is positive almost everywhere.
Indeed, in case~\ref{it:conformal-cap-axial}, $\xi$ is radial.
Thus, the energy decreases strictly for $\tau>0$, proving the lemma.
\end{proof}

\subsection{The energy as a function of the radius}\label{sec:cap-energy}
Write $n=m-1$, $d=m-p$ and
\[
 E_\odot(R)=E_p(u_\odot|_{B_R})
 =\sigma_n n^{p/2}\int_0^R\sin^{d-1}r\dd r.
\]
We extend the cap energy to all radii by setting
\begin{equation}\label{eq:extended-energy}
 E(R)=
 \begin{cases}
 E_\odot(R),&0\le R\le R_\infty,\\
 E_p(v_R),&R_\infty<R<\pi,\\
 m^{p/2}\sigma_m,&R=\pi.
 \end{cases}
\end{equation}
We also put $F(R)=\pi/2$ for $0<R\le R_\infty$.

\begin{lemma}\label{lem:cap-energy}
The function $E$ belongs to $C([0,\pi])\cap C^1((0,\pi))$ and
\begin{equation}\label{eq:energy-derivative}
 E'(R)=\sigma_n n^{p/2}\sin^p F(R)\sin^{d-1}R.
\end{equation}
In particular, $E(R)<E_\odot(R)$ for $R_\infty<R\le\pi$.
\end{lemma}
\begin{proof}
For $R_\infty<R<\pi$, we have
$E(R)=\sigma_n\int_0^R w_f^p\sin^n r\dd r$.
By \eqref{eq:profile-bound}, the integrand is bounded by
$C\sin^{d-1}r$, which is integrable since $d>0$. Dominated
convergence and Lemma~\ref{lem:profiles} give
\begin{equation}\label{eq:cap-energy-limits}
 \lim_{R\downarrow R_\infty}E_p(v_R)=E_\odot(R_\infty),\qquad
 \lim_{R\uparrow\pi}E_p(v_R)=m^{p/2}\sigma_m.
\end{equation}
Differentiating the integral, we see that the terms involving $\partial_R f$
vanish by the profile equation and
$[\sin^n r\,w_f^{p-2}\partial_r f\,\partial_R f]_0^R=0$.
The upper endpoint gives \eqref{eq:energy-derivative} by the Neumann
condition. If $R_\infty>0$, the derivative agrees at $R_\infty$ with
$E_\odot'$ by \eqref{eq:equator-limit}. Finally, $E'<E_\odot'$ on
$(R_\infty,\pi)$ since $\pi/2<F(R)<\pi$ there.
\end{proof}

\subsection{The range of existence}\label{sec:profile-range}
We use the equator map to determine which caps admit a regular profile.
For $0<R<\pi$, consider the quadratic form
\begin{equation}\label{eq:equator-form}
 \mathcal Q_R[\psi]=\int_0^R\sin^{d+1}r
 \left((\psi')^2-\frac{n}{\sin^2r}\psi^2\right)\dd r
\end{equation}
on smooth functions vanishing near $0$, with no condition at $R$.
Up to a positive factor, this is the radial part of
\eqref{eq:cap-spectral-form} for $w_\odot=|\mathrm{d}u_\odot|
=\sqrt n/\sin r$.

\begin{proposition}\label{prop:profile-range}
For $2\le p<m$ and $0<R<\pi$, the problem \eqref{eq:cap-profile}
has a regular solution if and only if $\ind \mathcal Q_R\ge2$. In particular,
\begin{align}
 R_\infty=0 &\quad\Longleftrightarrow\quad (m-p)^2<4(m-1),
 \label{eq:all-radii}\\
 R_\infty<\pi/2 &\quad\Longleftrightarrow\quad m<2p+3.
 \label{eq:hemisphere-range}
\end{align}
In the latter case, the solution of \eqref{eq:profile} is unique.
\end{proposition}

\begin{proof}
Suppose first that $0<R\le R_\infty$. A two-dimensional negative
subspace for $\mathcal Q_R$ would give one for the radial part of
\eqref{eq:cap-spectral-form} on $B_b$ for $b>R_\infty$ sufficiently
close to $R_\infty$. Indeed, extend each function constantly from
$R$ to $b$. The contribution of $[R,b]$ is nonpositive, and on
$[0,R]$, the forms converge on this subspace to
$\sigma_n n^{(p-2)/2}\mathcal Q_R$ by \eqref{eq:equator-limit}, since the
functions vanish near the pole. The constant extensions are admissible
radial $H^1$ functions, so this contradicts the computation of the radial
index in Step~2 of Lemma~\ref{lem:profiles}.

Conversely, let $R>R_\infty$ and let $q$ be the north pole.
Choose $\tau\in\R$ so that the last component $\psi$ of
$V=\gamma_\tau^q\circ v_R$ has zero mean
with respect to $w_\odot^p\dd v_{\Sph^m}$. This is possible since
$\psi\to\pm1$ almost everywhere as $\tau\to\pm\infty$.
Since the first $m$ components of $V$ are
$\theta\sqrt{1-\psi^2}$, we have
$|\mathrm{d}V|^2\ge(\psi')^2+w_\odot^2(1-\psi^2)$. Thus,
\[
 \sigma_n n^{(p-2)/2}\mathcal Q_R[\psi]
 \le\int_{B_R}w_\odot^{p-2}|\mathrm{d}V|^2\dd v_{\Sph^m}-E_\odot(R)
 \le E_\odot(R)^{1-2/p}E_p(V)^{2/p}-E_\odot(R)<0
\]
by H\"older's inequality and Lemmas~\ref{lem:conformal-cap}
and~\ref{lem:cap-energy}. Since $\mathcal Q_R[1,\psi]=0$ and $\mathcal Q_R[1]<0$,
the same integral expression defines a negative definite form on
$\operatorname{span}\{1,\psi\}$. To make these functions admissible,
multiply them by a cutoff that vanishes on $[0,\varepsilon]$,
equals one on $[2\varepsilon,R]$ and has derivative bounded by
$C/\varepsilon$. Since $1$ and $\psi$ are smooth at the pole and $d>0$,
the change in the quadratic form is $O(\varepsilon^d)$ uniformly
on bounded subsets of this finite-dimensional space. Thus,
$\ind\mathcal Q_R\ge2$.

To prove the two equivalences, set $\psi=(\sin r)^{-\gamma}y$ and
$\beta=d+1-2\gamma$. Integration by parts gives
\begin{equation}\label{eq:equator-substitution}
 \begin{aligned}
 \mathcal Q_R[\psi]
 &=\int_0^R\sin^\beta r\left((y')^2-\gamma(\gamma+\beta)y^2
 +\frac{\gamma(d-\gamma)-n}{\sin^2r}y^2\right)\dd r\\
 &\quad-\gamma\sin^\beta R\cot R\,y(R)^2.
 \end{aligned}
\end{equation}
First, take $\gamma=d/2$, so that $\beta=1$. If $d^2<4n$, fix a
nonzero $\eta\in C_0^\infty((0,1))$ and take
$y(r)=\eta((-\log r-L)/L)$. As $L\to\infty$, the derivative term
is $O(L^{-1})$, while $\int y^2/\sin r\dd r$ grows linearly in $L$.
Choosing disjoint supports, we obtain arbitrarily many negative directions
on every cap. If $d^2\ge4n$, the form is nonnegative for all
sufficiently small $R$ on the subspace $y(R)=0$. Indeed, for
$R\le\pi/2$, Cauchy--Schwarz and monotonicity of $\sin r$ give
\[
 \int_0^R y^2\sin r\dd r\le R^2\int_0^R(y')^2\sin r\dd r
 \qquad\text{if }y(R)=0.
\]
This proves \eqref{eq:all-radii}.

It remains to consider $R=\pi/2$ when $d^2\ge4n$. Then $d>4$
since $n=d+p-1>d$. Take $\gamma=2$ and $\beta=d-3>1$.
The boundary term in \eqref{eq:equator-substitution} vanishes and
\[
 \mathcal Q_{\pi/2}[\psi]
 =\int_0^{\pi/2}\sin^\beta r
 \left((y')^2-2(\beta+2)y^2+
 \frac{m-2p-3}{\sin^2r}y^2\right)\dd r.
\]
The function $z(r)=\cos^2r-1/(\beta+2)$ satisfies
\[
 -(\sin^\beta r\,z')'=2(\beta+2)\sin^\beta r\,z,\qquad
 z'(\pi/2)=0.
\]
Thus, the sum of the first two terms is nonpositive on $\operatorname{span}\{1,z\}$. If $m<2p+3$, the last term makes
it negative definite there. Since $\beta>1$, we may cut off near $0$.

If $m\ge2p+3$, let $r_0$ be the unique zero of $z$ in $(0,\pi/2)$.
For $y(r_0)=0$, integration by parts on either side of $r_0$ gives
\[
 \mathcal Q_{\pi/2}[\psi]\ge
 \int_0^{\pi/2}\sin^\beta r\,\bigl((y')^2-2(\beta+2)y^2\bigr)\dd r
 =\int_0^{\pi/2}\sin^\beta r\,z^2\bigl((y/z)'\bigr)^2\dd r\ge0.
\]
Hence, $\ind\mathcal Q_{\pi/2}\le1$. Together with the case $d^2<4n$,
which implies $m<2p+3$, this proves \eqref{eq:hemisphere-range}.
\end{proof}

\begin{remark}
The two cases of Corollary~\ref{cor:complete} admit a common formula
in terms of the boundary angle. Indeed, by
Proposition~\ref{prop:profile-range}, $2E(\pi/2)$ equals $E_p(u_2)$
if $m<2p+3$ and $E_p(u_\odot)$ otherwise. Integrating
\eqref{eq:energy-derivative} therefore gives, for every $2\le p<m$,
\[
 \Lambda_{2,p}(\Sph^m)=(m-1)\left(
 2\sigma_{m-1}\int_0^{\pi/2}
 \sin^p F(R)\sin^{m-1-p}R\dd R\right)^{2/p},
\]
where $F(R)=\pi/2$ for $0<R\le R_\infty$.
\end{remark}

For the rest of the paper, we assume $2\le p<m<2p+3$.

\subsection{Spectrum of the reflected map}\label{sec:candidate}
By the Neumann condition and uniqueness for the initial-value problem
at $r=\pi/2$, the reflected profile $f_2$
is smooth across the equator. Since $f$ is regular at $r=0$,
$u_{2}$ is smooth at both poles. Thus, it is $p$-harmonic on the whole sphere. The function $w_{f_{2}}=|\mathrm{d}u_{2}|$ is radial and satisfies
$w_{f_{2}}>0$ for $0<r<\pi$ since $\sin f_{2}>0$, and
$w_{f_{2}}(0)=w_{f_{2}}(\pi)=\sqrt m\,f_{2}'(0)>0$. Consider the uniformly
elliptic scalar operator
\begin{equation}\label{eq:scalar-operator}
 \mathscr L h=\delta(w_{f_{2}}^{p-2}\mathrm{d}h)-w_{f_{2}}^ph.
\end{equation}
By $p$-harmonicity, all components of $u_{2}$ lie in $\ker\mathscr L$.

\begin{proposition}\label{prop:candidate}
The operator $\mathscr L$ satisfies
\begin{equation}\label{eq:candidate-spectrum}
 \begin{aligned}
 \ind\mathscr L&=2,\\
 \ker\mathscr L&=\operatorname{span}
 \{\cos f_{2},\theta_1\sin f_{2},\ldots,\theta_m\sin f_{2}\}.
 \end{aligned}
\end{equation}
\end{proposition}
\begin{proof}
Decompose the functions on $\Sph^m$ into their even and odd parts
with respect to reflection across the equator. Up to a factor of two,
the corresponding quadratic forms are the Neumann and Dirichlet forms
on the hemisphere, respectively.

By Step~2 of Lemma~\ref{lem:profiles}, the Neumann form $\mathfrak q$
has index one on radial functions and is nonnegative on the first
spherical harmonics. For normalized spherical harmonics $Y_\ell$ of
degree $\ell\ge2$ and $Y_1$ of degree one, we have
\begin{equation}\label{eq:angular-form}
 \mathfrak q[\psi Y_\ell]-\mathfrak q[\psi Y_1]
 =(\ell-1)(\ell+m-1)\int_0^{\pi/2}w_f^{p-2}\psi^2\sin^{m-3}r\dd r.
\end{equation}
Thus, $\ind\mathfrak q=1$ and $\ker\mathfrak q$ is spanned by the
components of $v_{\pi/2}$.

Since $\cos f(\pi/2)\ne0$, every radial $H^1$ function on the hemisphere
is uniquely a sum of a function in $H^1_0$ and a multiple of $\cos f$.
The latter spans the radial kernel of $\mathfrak q$, so the radial
Dirichlet form has index one and trivial kernel. On the first spherical
harmonics, the Dirichlet form is positive since the traces of
$\theta_i\sin f$ are linearly independent. On the higher
spherical harmonics it is positive by \eqref{eq:angular-form}, which
also applies to the Dirichlet form. This proves \eqref{eq:candidate-spectrum}.
\end{proof}

\begin{corollary}\label{cor:candidate-attains}
For the pair $(|\mathrm{d}u_{2}|^{p-2},|\mathrm{d}u_{2}|^p)$, the first weighted eigenvalues
satisfy
\begin{equation}\label{eq:candidate-attains}
 0=\lambda_0<\lambda_1<\lambda_2=1,
\end{equation}
and the eigenspace corresponding to $\lambda_2=1$ has dimension
$m+1$ and is spanned by the components of $u_{2}$.
\end{corollary}
\begin{proof}
By \eqref{eq:minmax} and \eqref{eq:scalar-operator}, the number of
weighted eigenvalues $\lambda_j<1$ is $\ind\mathscr L$, while
the eigenspace corresponding to $\lambda_j=1$ is $\ker\mathscr L$.
The result follows from Proposition~\ref{prop:candidate}.
\end{proof}

\section{Complementary caps and balanced test maps}\label{sec:test-maps}

\subsection{The energy of complementary caps}
We first compare the sum of the energies in \eqref{eq:extended-energy}
with the energy of the reflected map.

\begin{proposition}\label{prop:complementary-energy}
For $0\le R\le\pi$,
\begin{gather}
 E(R)+E(\pi-R)\le E_p(u_2),\label{eq:cap-sum}\\
 m^{p/2}\sigma_m<E_p(u_2)<E_p(u_\odot).\label{eq:strict-lower}
\end{gather}
Equality in \eqref{eq:cap-sum} holds exactly when $R=\pi/2$.
\end{proposition}
\begin{proof}
For $0<R<\pi/2$, we have $\pi/2\le F(R)<F(\pi-R)<\pi$ since
$R_\infty<\pi/2$. Thus, by \eqref{eq:energy-derivative},
\[
 \frac{\mathrm{d}}{\mathrm{d}R}\bigl(E(R)+E(\pi-R)\bigr)
 =\sigma_n n^{p/2}\sin^{d-1}R
 \bigl(\sin^pF(R)-\sin^pF(\pi-R)\bigr)>0.
\]
By symmetry, the sum has its unique maximum at $\pi/2$, where it
equals $E_p(u_2)$. At $R=0$, the sum is $m^{p/2}\sigma_m$.
The upper bound in \eqref{eq:strict-lower} follows from
$E(\pi/2)<E_\odot(\pi/2)$.
\end{proof}

\subsection{Gluing complementary caps}\label{sec:gluing}
In the rest of this section, we assume $p\le m-1$. For $0<R\le R_\infty$,
we put $f(r;R)=\pi/2$ for $0<r\le R$, i.e., $v_R=u_\odot|_{B_R}$.
Thus, $E_p(v_R)=E(R)$ for every $0<R<\pi$.

For $q\in\Sph^m$ and $0<R<\pi$, let $B_R(q)$ denote the spherical
cap of radius $R$ about $q$, so
$\partial B_R(q)=\partial B_{\pi-R}(-q)$.
Let $\rho_q$ be the reflection across $q^\perp$,
$\rho_q(X)=X-2(q\cdot X)q$. For $X=\theta \sin r+q\cos r$, with
$\theta\in\Sph^m\cap q^\perp$, write
\[
 v_{q,R}(X)=\theta\sin f(r;R)+q\cos f(r;R).
\]
If $R\le R_\infty$, we assign an arbitrary value at $q$.

For $\pi/2\le R<\pi$, the boundary angles of $v_{q,R}$ and
$\rho_q\circ v_{-q,\pi-R}$ about $q$ are $F(R)$ and $F(\pi-R)$,
respectively. To match them, we use the axial conformal transformation
\[
 \gamma_\beta^q(\theta\sin t+q\cos t)
 =\theta\sin\Phi_\beta(t)+q\cos\Phi_\beta(t),\qquad
 \tan\frac{\Phi_\beta(t)}2=e^{-\beta}\tan\frac t2.
\]
Set
\begin{equation}\label{eq:glued-map}
 U_{q,R}(X)=
 \begin{cases}
  v_{q,R}(X),&r\le R,\\[2pt]
  \gamma_\beta^q\circ\rho_q\circ v_{-q,\pi-R}(X),&r\ge R,
 \end{cases}
 \qquad
 \beta=\log\frac{\tan(F(\pi-R)/2)}{\tan(F(R)/2)}.
\end{equation}
Both expressions equal $\theta\sin F(R)+q\cos F(R)$ at $r=R$.
Since the two maps belong to $W^{1,p}$ on their respective caps,
$U_{q,R}\in W^{1,p}(\Sph^m,\Sph^m)$.
For $0<R<\pi/2$, define $U_{q,R}=\rho_q\circ U_{-q,\pi-R}$.
Since $\beta=0$ for $R=\pi/2$, we have
\begin{equation}\label{eq:glued-symmetries}
 U_{-q,\pi-R}=\rho_q\circ U_{q,R},\qquad U_{q,\pi/2}=u_2^q,
\end{equation}
where $u_2^q$ denotes the map $u_2$ with polar axis $q$.

\begin{proposition}\label{prop:glued-energy}
For every $q\in\Sph^m$, $0<R<\pi$ and every conformal automorphism
$T$ of $\Sph^m$,
\begin{equation}\label{eq:glued-energy}
 E_p(T\circ U_{q,R})\le E_p(u_2).
\end{equation}
Equality holds exactly when $R=\pi/2$ and $T$ is an isometry.
\end{proposition}
\begin{proof}
Let us first check that the inequality in
Lemma~\ref{lem:conformal-cap}\ref{it:conformal-cap-all} also holds
for $0<R\le R_\infty$. Write $T^*g=\kappa^2g$. Since $p\le n=m-1$
and $T$ maps the equator onto a round sphere of area at most $\sigma_n$,
H\"older's inequality gives
\[
 \frac{E_p(T\circ v_R)}{E(R)}
 =\frac1{\sigma_n}\int_{\Sph^n}\kappa^p\dd v_{\Sph^n}
 \le\left(\frac1{\sigma_n}\int_{\Sph^n}\kappa^n\dd v_{\Sph^n}\right)^{p/n}
 \le1.
\]
Applying the conformal comparison on both caps and using
\eqref{eq:cap-sum}, we obtain
\[
 E_p(T\circ U_{q,R})\le E(R)+E(\pi-R)\le E_p(u_2).
\]
Equality requires $R=\pi/2$. In this case, both profiles are regular
and $\beta=0$, so the equality statement follows from
Lemma~\ref{lem:conformal-cap}\ref{it:conformal-cap-all}.
\end{proof}
\subsection{Balancing two measures}\label{sec:balance}
To obtain \eqref{eq:orthogonality}, we follow
\cite[Sections~2.7--2.8]{Kim}. See also
\cite[Lemma~4.2 and proof of Proposition~4.1]{KarpukhinStern} for a
related argument in dimension two.

Let $\nu$ be a finite, nonzero, atomless positive measure on a unit
sphere. By \cite[Corollary~5]{Laugesen}, there is a unique parameter
$b(\nu)$ in the open unit ball satisfying
\begin{equation}\label{eq:center}
 \int T_{b(\nu)}(y)\dd\nu(y)=0.
\end{equation}
The parameter $b(\nu)$ depends continuously on $\nu$ under weak
convergence of nonatomic measures. For an orthogonal isomorphism $Q$, uniqueness and covariance
of the M\"obius transformations give $b(Q_*\nu)=Qb(\nu)$.

Let $\mu\in\mathcal M^c(\Sph^m)$, $\mu\gneq0$, and suppose that
\begin{equation}\label{eq:trace}
 \|h\|_{L^2(\mu)}\le C\|h\|_{W^{1,p}(\Sph^m)}
 \qquad\text{for all }h\in C^\infty(\Sph^m).
\end{equation}
We understand integration against $\mu$ via the continuous trace map
$W^{1,p}(\Sph^m)\to L^2(\mu)$.

Note that $(U_{q,R})_*\mu$ is nonatomic. Indeed, on each cap with a
regular profile, $U_{q,R}$ is injective. The equator map occurs only
if $R_\infty>0$, in which case $p<m-1$ by \eqref{eq:all-radii}.
Its fibers lie in meridians, which have zero $p$-capacity and hence
zero $\mu$-measure by \eqref{eq:trace}.

\begin{lemma}\label{lem:balance}
Let $\mu$ be as above and $\varphi\in L^2(\mu)$. Then there exists
$\Psi\in W^{1,p}(\Sph^m,\Sph^m)$ such that
\begin{equation}\label{eq:balanced-map}
 \int_{\Sph^m}\Psi\dd\mu=0,\qquad
 \int_{\Sph^m}\varphi\Psi\dd\mu=0,\qquad E_p(\Psi)\le E_p(u_2).
\end{equation}
If $E_p(\Psi)=E_p(u_2)$, then $\Psi$ coincides with $u_2$ up to domain and
target isometries.
\end{lemma}
\begin{proof}
Set $U_{q,\pi}=\operatorname{id}$. Note that \eqref{eq:glued-energy}
also holds at $R=\pi$, with strict inequality, since
$E_p(T)\le m^{p/2}\sigma_m<E_p(u_2)$ by H\"older's inequality
and \eqref{eq:strict-lower}. For $q\in\Sph^m$ and $\pi/2\le R\le\pi$, put
\[
 c_{q,R}=b((U_{q,R})_*\mu),\qquad
 W(q,R)=\int_{\Sph^m}\varphi\,(T_{c_{q,R}}\circ U_{q,R})\dd\mu.
\]
By Lemma~\ref{lem:profiles}, in particular \eqref{eq:cap-limits} and
\eqref{eq:equator-limit}, if $(q_j,R_j)\to(q,R)$, then
$U_{q_j,R_j}\to U_{q,R}$ pointwise outside $\{q,-q\}$.
Thus, by dominated convergence, $(U_{q_j,R_j})_*\mu$ converges weakly
to $(U_{q,R})_*\mu$. Hence, $c_{q,R}$ is continuous and, again by
dominated convergence, so is $W$.

By \eqref{eq:glued-symmetries} and the equivariance of the center,
\begin{equation}\label{eq:balance-reflection}
 W(-q,\pi/2)=\rho_q W(q,\pi/2),\qquad
 W(q,\pi)=\int_{\Sph^m}\varphi T_{b(\mu)}\dd\mu.
\end{equation}
If $W$ never vanishes, then $G_R(q)=W(q,R)/|W(q,R)|$ gives a homotopy
between $G_{\pi/2}$ and a constant map. This contradicts
\cite[Claim~3]{Petrides}, since \eqref{eq:balance-reflection} implies
that $\deg G_{\pi/2}$ is odd. At a zero $(q,R)$ of $W$, the map
$\Psi=T_{c_{q,R}}\circ U_{q,R}$ satisfies \eqref{eq:orthogonality}.
The energy estimate and the equality case follow from
Proposition~\ref{prop:glued-energy} and \eqref{eq:glued-symmetries}.
\end{proof}
\section{Proof of Theorem~\ref{thm:main} for \texorpdfstring{$p\le m-1$}{p <= m-1}}\label{sec:mainproof}
The analogue of Lemma~\ref{lem:balance} for $m-1<p<m$ is proved in
Appendix~\ref{sec:near-conformal}, and the argument below applies in both ranges.

\subsection{The upper bound and attainment}
\begin{proof}
Let $\alpha\in L^{q_p}(\Sph^m)$ and $\mu\in\mathcal M^c(\Sph^m)$
with $\alpha\gneq0$ and $\mu\gneq0$, and set $\lambda=\lambda_2(\alpha,\mu)$.
The case $\lambda=0$ is immediate.
Suppose now that $\lambda>0$. By \cite[Proposition~2.35]{VinokurovPHarm}
and H\"older's inequality, we obtain \eqref{eq:trace}.
Write the subspace of eigenfunctions with lower eigenvalues, given by \cite[Proposition~2.39]{VinokurovPHarm},
as $V=\operatorname{span}\{1,\varphi\}$, with $\varphi=0$ if $\dim V=1$.
This is the choice of $\varphi$ in \eqref{eq:orthogonality}.

Choose $\Psi$ as in Lemma~\ref{lem:balance}. By \eqref{eq:balanced-map},
its components are orthogonal to $V$ in $L^2(\mu)$. Hence, by the same proposition,
\begin{equation}\label{eq:coordinate-Rayleigh}
 \lambda\int_{\Sph^m}\Psi_j^2\dd\mu\le
 \int_{\Sph^m}\alpha|\mathrm{d}\Psi_j|^2\dd v_{\Sph^m},
 \qquad j=1,\ldots,m+1.
\end{equation}
Summing over $j$ and applying H\"older's
inequality gives
\begin{equation}\label{eq:upper-chain}
 \lambda\mu(\Sph^m)\le\int_{\Sph^m}\alpha|\mathrm{d}\Psi|^2\dd v_{\Sph^m}
 \le\|\alpha\|_{L^{q_p}}E_p(\Psi)^{2/p}
 \le\|\alpha\|_{L^{q_p}}E_p(u_{2})^{2/p}.
\end{equation}
This proves \eqref{eq:mainbound}. By \eqref{eq:candidate-attains}
and the normalization of $\bar\lambda_{2,p}$, the pair
$(|\mathrm{d}u_{2}|^{p-2},|\mathrm{d}u_{2}|^p)$ attains equality,
which proves \eqref{eq:mainvalue}.
\end{proof}

\subsection{Rigidity}
\begin{proof}
Suppose that equality holds in \eqref{eq:mainbound}. By
\eqref{eq:upper-chain}, $E_p(\Psi)=E_p(u_2)$. By the equality case in
Lemma~\ref{lem:balance}, we may assume, up to isometries of the domain
and the target, that $\Psi=u_2$.
Equality in H\"older's inequality in \eqref{eq:upper-chain} implies
that $\alpha$ is proportional to $|\mathrm{d}\Psi|^{p-2}$ a.e. for
$p>2$. For $p=2$, the same conclusion follows from
$\alpha\le\|\alpha\|_{L^\infty}$ and $|\mathrm{d}\Psi|^2>0$.

Moreover, equality holds in \eqref{eq:coordinate-Rayleigh} for every $j$.
By \cite[Proposition~2.39]{VinokurovPHarm} and \eqref{eq:pharm},
\[
 \lambda\Psi\mu=\delta(\alpha\mathrm{d}\Psi)
 =c|\mathrm{d}\Psi|^p\Psi\dd v_{\Sph^m},
 \qquad \alpha=c|\mathrm{d}\Psi|^{p-2}.
\]
Taking the scalar product with $\Psi$, we obtain
$\lambda\mu=c|\mathrm{d}u_2|^p\dd v_{\Sph^m}$.
The converse follows from \eqref{eq:candidate-attains} and
the invariance of $\bar\lambda_{2,p}$ under rescaling the weights
and domain isometries.

Finally, let $u$ be a smooth nonconstant $p$-harmonic map with
$\lambda_2(|\mathrm{d}u|^{p-2},|\mathrm{d}u|^p)=1$ and $E_p(u)=E_p(u_{2})$. The pair
induced by $u$ attains equality in \eqref{eq:mainbound}. After a domain
isometry, its energy density is therefore proportional to that of
$u_{2}$, and $E_p(u)=E_p(u_{2})$ gives
$|\mathrm{d}u|^p=|\mathrm{d}u_{2}|^p$. By \eqref{eq:pharm}
and \eqref{eq:scalar-operator}, the components of $u$ lie in
$\ker\mathscr L$, which by \eqref{eq:candidate-spectrum} is
spanned by the components of $u_{2}$. Consequently, $u=Au_{2}$ for a linear map
$A:\R^{m+1}\to\R^{N+1}$. The image of $u_{2}$ contains a hemisphere,
and $|Au_{2}|=1$ implies that the quadratic form $|Ay|^2-|y|^2$
vanishes on an open cone. Thus, $A$ is a linear isometric embedding.
Conversely, domain isometries and linear isometric target embeddings
preserve $p$-harmonicity, energy and the weighted spectrum. This
completes the proof of Theorem~\ref{thm:main} for $p\le m-1$.
\end{proof}
\appendix
\section{Proof of Theorem~\ref{thm:main} for \texorpdfstring{$m-1<p<m$}{m-1<p<m}}\label{sec:near-conformal}
Unless otherwise stated, $m-1<p<m$ in this appendix. In particular, $R_\infty=0$
by Proposition~\ref{prop:profile-range}, so $v_R$ exists and
$E(R)=E_p(v_R)$ for every $0<R<\pi$. In view of Section~\ref{sec:mainproof},
it suffices to establish the analogue of Lemma~\ref{lem:balance} in this range.

\subsection{Conformal comparisons}\label{sec:domain-comparison}
In addition to Lemma~\ref{lem:conformal-cap}\ref{it:conformal-cap-axial},
we need a comparison for conformal automorphisms of the domain.
Recall that $d=m-p$. For $m=3$ and $1/2\le d\le1$, put
\[
 R_*=\pi-2\arctan\frac{2d-1}{2\sqrt6\,d}.
\]

\begin{lemma}\label{lem:domain-cap}
Let $v:B_R(q)\to\Sph^N$ be a Lipschitz map whose
energy density $|\mathrm{d}v|^p$ is radial about $q$. Suppose that at least one of the following conditions holds:
\begin{enumerate}[label=\textup{(\roman*)},leftmargin=*]
 \item $0<2d\le m-2$;
 \item $m=3$, $1/2<d<1$ and $R\le R_*$.
\end{enumerate}
Then, for every conformal automorphism $A$ of $B_R(q)$,
\begin{equation}\label{eq:domain-cap}
 E_p(v\circ A)\le E_p(v).
\end{equation}
If $E_p(v)>0$, equality holds exactly when $A$ is an isometry.
\end{lemma}
\begin{proof}
Write $(A^{-1})^*g=\kappa^2g$. By a change of variables,
\[
 E_p(v\circ A)=\int_{B_R(q)}|\mathrm{d}v|^p\kappa^d\dd v_{\Sph^m}.
\]
Since $|\mathrm{d}v|^p$ is radial, it suffices to prove that
\begin{equation}\label{eq:angular-average}
 \langle\kappa^d\rangle:=\frac1{\sigma_{m-1}}
 \int_{\Sph^{m-1}}\kappa^d\dd\theta\le1,\qquad 0<r<R,
\end{equation}
with strict inequality unless $A$ is an isometry.

Put $s=\log\tan(R/2)$, so that $\cosh s=1/\sin R$ and $\sinh s=-\cot R$.
The map $P=\gamma_s^q$ takes $B_R(q)$ onto the hemisphere centered at $q$.
Up to postcomposition with an isometry fixing $q$, we have
$PA^{-1}P^{-1}=\gamma_t^{e_1}$ for some unit vector $e_1\perp q$
and $t\ge0$. Indeed, this holds on the equator by \eqref{eq:mobius},
and the boundary values determine a conformal automorphism of the
hemisphere. Writing $\theta_1=\theta\cdot e_1$ and applying
\eqref{eq:flow-factor} to the three factors of $P^{-1}\gamma_t^{e_1}P$,
we obtain
\begin{equation}\label{eq:domain-factor}
 \begin{aligned}
 \kappa^{-1}
 &=1+\cosh s\big((\cosh s+\cos r\sinh s)(\cosh t-1)+\theta_1\sin r\sinh t\big)\\
 &=1+a(\cosh t-1)+b\theta_1\sinh t,
 \end{aligned}
\end{equation}
where $a=(1-\cos R\cos r)/\sin^2R$ and $b=\sin r/\sin R$.
Suppose first that $2d\le m-2$ and put $\rho=\tanh(t/2)$. Since
$2a-1-b^2=(\cos r-\cos R)^2/\sin^2R\ge0$, we have
\[
 \kappa=\frac{1-\rho^2}{1+(2a-1)\rho^2+2b\rho\theta_1}
 \le\frac{1-\rho^2}{|\theta+b\rho e_1|^2}.
\]
The average of the superharmonic function $|y|^{-2d}$ over a unit
sphere is a radial superharmonic function of its center, hence is
bounded by its value at the origin. Thus,
$\langle\kappa^d\rangle\le(1-\rho^2)^d$, proving \eqref{eq:angular-average}
with strict inequality for $t>0$.

Suppose now that $m=3$, $1/2<d<1$ and $R\le R_*$. In the notation
of \eqref{eq:domain-factor}, put
\[
 u=\cosh t-1,\quad D=1+au,\quad V=b\sinh t,\quad
 L=\sqrt{D^2-V^2},\quad H=\frac{D+L}{2}.
\]
Since $\kappa=(D+V\theta_1)^{-1}$, direct integration gives
\[
 \langle\sqrt\kappa\rangle=H^{-1/2},\qquad
 \langle\kappa\rangle=\frac{\operatorname{arctanh}\xi}{H\xi}
 \le H^{-2/3}L^{-1/3},\qquad \xi=\frac{V}{D+L}.
\]
Here, $1-\xi^2=L/H$ and
$\operatorname{arctanh}\xi/\xi\le(1-\xi^2)^{-1/3}$ by comparison
of the power series, with the value at zero understood by continuity.
By H\"older's inequality,
\[
 \langle\kappa^d\rangle\le
 \langle\sqrt\kappa\rangle^{2(1-d)}\langle\kappa\rangle^{2d-1}
 \le (HL^\eta)^{-(1+d)/3},\qquad \eta=\frac{2d-1}{1+d}.
\]
The first inequality is strict for $t>0$ and $0<r<R$.

It remains to show that $HL^\eta\ge1$. We may assume $L<1$ since
$D\ge1$. Put $k=-\cos R$ and $z=(\cos r-\cos R)/\sin^2R$. Then
$a=1+kz$, $b^2=a^2-z^2$ and
\[
 L^2=(1-kzu)^2+(1-k^2)z^2u(u+2).
\]
Since $L<1$, we have $k>0$ and $u,z>0$. Thus, $\pi/2<R\le R_*$ and
\[
 c:=\tan^2R\ge4\tan^2((\pi-R_*)/2)=\frac{(2d-1)^2}{6d^2}
 \ge\frac{\eta^2}{1+\eta}.
\]
Put $y=L-1+kzu>0$. The identity for $L^2$ gives
$y(2L-y)=c(1-L+y)^2(1+2/u)$. Thus, $Luy\ge c(1-L+y)^2$, and
minimizing in $y$ gives
\[
 H-1=\frac{u+y}{2}\ge
 \frac12\left(y+\frac{c(1-L+y)^2}{Ly}\right)
 \ge(1-L)\frac{c+\sqrt{c(c+L)}}{L}.
\]
Finally,
\[
 \frac{c+\sqrt{c(c+L)}}{L}\ge
 \eta L^{-(1+\eta)/2}\ge\frac{L^{-\eta}-1}{1-L}.
\]
Indeed, the first inequality is equivalent to
$c(L^\eta+2\eta L^{-(1-\eta)/2})\ge\eta^2$, which follows from
$(1-\eta)L^\eta+2\eta L^{-(1-\eta)/2}\ge1+\eta$ by the weighted
arithmetic-geometric mean inequality. The second follows from
$\sinh(\eta s)\le\eta\sinh s$ for $s=-\frac12\log L$.
Thus, $H\ge L^{-\eta}$, which proves \eqref{eq:angular-average} also in this case.
\end{proof}

\subsection{The choice of the radius}\label{sec:choice-radius}
For the construction below, we need $R_0\in(\pi/2,\pi)$ such that
Lemma~\ref{lem:domain-cap} applies to every cap of radius $R\le R_0$ and
\begin{equation}\label{eq:transition-gap}
 E(\pi)+E(\pi-R_0)<E_p(u_2).
\end{equation}
If $2d\le m-2$, we may take $R_0$ sufficiently close to $\pi$
by \eqref{eq:strict-lower} and continuity of $E$.

For $m=3$ and $2<p<5/2$, we take $R_0=R_*$. In fact, for
$2\le p\le5/2$, setting $\delta=\pi-R_*$ and $B=3^{p/2}\sigma_3$, we have
\begin{equation}\label{eq:exceptional-gap}
 B+E(\delta)<(1+p/10)B<2E(\pi/2).
\end{equation}
Put $x=1-1/(2d)$, so that $\tan(\delta/2)=x/\sqrt6$.
By Lemma~\ref{lem:cap-energy} and the substitution $s=\tan(r/2)$,
\begin{equation}\label{eq:upper-equator}
 \frac{E(\delta)}B\le\frac{E_\odot(\delta)}B
 =\frac{2^{d+1}}\pi\left(\frac23\right)^{p/2}
 \int_0^{x/\sqrt6}\frac{s^{d-1}}{(1+s^2)^d}\dd s
 \le\frac{8}{3\pi\sqrt6}\frac{x^d}{d}.
\end{equation}
Since $1/2\le d\le1$, convexity in the exponent and
$\sqrt x\le x+1/4$ give
\[
 x^d\le 2(1-d)\sqrt x+(2d-1)x\le x+\frac{1-d}{2}.
\]
Recalling that $x=1-1/(2d)$, we obtain
\[
 \frac{x^d}{d}\le\frac12+x-2x^2<\frac{5-2x}{7}\le\frac{2p}{7},
\]
since $28x^2-18x+3>0$ and $d\le1/2+x$.
Thus, $E(\delta)<pB/10$ by \eqref{eq:upper-equator}.

To estimate $E(\pi/2)$ from below, put $D=1+2\sin^2r$ and
$V=24/D^2-1>0$ on the hemisphere.
One checks that
\[
 (\Delta-V)\left(\frac{\sin r}{D}\theta_i\right)=0,\qquad
 (\Delta-V)\left(\frac{1-2\sin^2r}{D}\right)
 =\frac{1-2\sin^2r}{D}.
\]
Both functions satisfy the Neumann condition. Since $\sin r/D>0$
for $0<r\le\pi/2$ and the radial eigenfunction has exactly one zero,
Sturm oscillation implies that the form of $\Delta-V$ is nonnegative
on the first spherical harmonics and that the second radial eigenvalue
is $1$. Since $V>0$, the radial form has index one. Using the comparison
\eqref{eq:angular-form} for the higher angular modes with the gradient
weight equal to one, we obtain $\ind(\Delta-V)=1$.
Thus, $\lambda_1(1,V)\ge1$.

Choose an axial conformal transformation $T$ so that
$T\circ v_{\pi/2}$ has zero mean with respect to $V\dd v_{\Sph^3}$.
Indeed, the angular components have zero mean for every such
transformation, and the mean of the last component tends to
$\pm\int_{B_{\pi/2}} V\dd v_{\Sph^3}$ as the axial parameter tends to
$\pm\infty$. Using its components as test functions, we obtain
\[
 \int_{B_{\pi/2}}V\dd v_{\Sph^3}
 \le E_2(T\circ v_{\pi/2})
 \le (\sigma_3/2)^{1-2/p} E(\pi/2)^{2/p},
\]
where the second inequality follows from H\"older's inequality and
Lemma~\ref{lem:conformal-cap}. Equivalently,
\begin{equation}\label{eq:hemisphere-lower}
 \left(\frac{2E(\pi/2)}B\right)^{2/p}
 \ge\frac{2}{3\sigma_3}\int_{B_{\pi/2}}V\dd v_{\Sph^3}
 =\frac13\left(\frac8{\sqrt3}-1\right)>\frac65.
\end{equation}
Here, $\int_0^{\pi/2}\sin^2r\,D^{-2}\dd r=\pi/(12\sqrt3)$
by the substitution $s=\tan r$. Thus,
$2E(\pi/2)>(6/5)^{p/2}B\ge(1+p/10)B$, proving \eqref{eq:exceptional-gap}.

\subsection{The modified test family}
We use the notation of Section~\ref{sec:gluing}.

\begin{proposition}\label{prop:test-family}
There is a family of Lipschitz maps $\widehat U_{q,R,T}$, where
$q\in\Sph^m$, $R\in[\pi/2,\pi]$ and $T$ ranges over conformal
automorphisms of $\Sph^m$, with the following properties:
\begin{enumerate}[label=\textup{(\roman*)},leftmargin=*]
 \item $\widehat U_{q,\pi,T}=T$ and $\widehat U_{q,\pi/2,\mathrm{id}}=u_2^q$.
 For every finite nonatomic positive measure $\mu$, the maps depend
 continuously on the parameters in $L^1(\mu)$.
 \item
 \begin{equation}\label{eq:family-symmetry}
 \widehat U_{-q,\pi/2,\rho_q T\rho_q}=\rho_q\circ\widehat U_{q,\pi/2,T}.
 \end{equation}
 \item For every finite atomless positive measure $\mu$, uniformly in
 $q$ and $R$, as $|b|\to1$,
 \begin{equation}\label{eq:family-concentration}
 \int_{\Sph^m}(\widehat U_{q,R,T_b}-b)\dd\mu\to0.
 \end{equation}
 \item
 \begin{equation}\label{eq:modified-energy}
 E_p(\widehat U_{q,R,T})\le E_p(u_2),
 \end{equation}
 with equality only if $R=\pi/2$ and $\widehat U_{q,\pi/2,T}=Q\circ u_2^q$
 for some isometry $Q$ of $\Sph^m$.
\end{enumerate}
\end{proposition}
\begin{proof}
Let $R_0$ be as in Section~\ref{sec:choice-radius}. By continuity,
we can choose $R_1\in(\pi/2,R_0)$ such that \eqref{eq:transition-gap}
holds with $R_1$ in place of $R_0$.
Let $\widetilde R$ depend continuously on $R$, with $R\le\widetilde R\le\pi$,
$\widetilde R=R$ for $R\le R_1$ and $\widetilde R=\pi$ for $R\ge R_0$.

Set $f(r;\pi)=r$ and $v_{q,\pi}=\mathrm{id}$. For $R<\pi$, define
\begin{equation}\label{eq:near-glued-map}
 V_{q,R}(X)=
 \begin{cases}
 v_{q,\widetilde R}(X),&r\le R,\\[2pt]
 \gamma_\beta^q\circ\rho_q\circ v_{-q,\pi-R}(X),&r\ge R,
 \end{cases}
 \qquad
 \beta=\log\frac{\tan(F(\pi-R)/2)}{\tan(f(R;\widetilde R)/2)}.
\end{equation}
The restrictions of $V_{q,R}$ to the complementary caps
$B_+=B_R(q)$ and $B_-=B_{\pi-R}(-q)$ are homeomorphisms onto
the same cap $C=B_{f(R;\widetilde R)}(q)$ and agree on the common boundary.

Let $D_\pm:B_\pm\to C$ be the conformal maps of the form
$\gamma_{\tau_+}^q$ and $\gamma_{\tau_-}^q\circ\rho_q$, respectively.
On the common boundary, $D_+=D_-=V_{q,R}$ since all three maps preserve
the angular coordinate.

Given $T$, choose an isometry $Q$ and $\tau\in\R$ so that
$S=Q\circ\gamma_\tau^q$ maps $C$ onto $T(C)$. We set
\begin{equation}\label{eq:modified-map}
 \widehat U_{q,R,T}|_{B_\pm}=S\circ V_{q,R}\circ A_\pm,
 \qquad
 A_\pm=D_\pm^{-1}\circ S^{-1}\circ T\circ D_\pm.
\end{equation}
Then $A_\pm$ are conformal automorphisms of $B_\pm$, and both
expressions agree with $T\circ V_{q,R}$ on the common boundary.
The choice of $S$ is immaterial. Indeed, its axial parameter is
determined by the radius of $T(C)$, and any two choices differ by
precomposition with an isometry fixing $q$, which commutes with
$V_{q,R}$ and $D_\pm$.

Set $\widehat U_{q,\pi,T}=T$. For $R=\pi/2$, we have $V_{q,R}=u_2^q$.
Taking $S=T=\mathrm{id}$ gives $\widehat U_{q,\pi/2,\mathrm{id}}=u_2^q$.
Replacing $q$ by $-q$ exchanges the hemispheres and postcomposes
$V_{q,\pi/2}$ and $D_\pm$ with $\rho_q$. Taking $\rho_q S\rho_q$
in place of $S$ gives \eqref{eq:family-symmetry}.

We claim that
\begin{equation}\label{eq:family-cap-energy}
 E_p(\widehat U_{q,R,T})\le E(\widetilde R)+E(\pi-R).
\end{equation}
For $R<\pi$, $S\circ V_{q,R}$ has radial energy density on each cap.
On $B_-$, Lemma~\ref{lem:domain-cap} applied to $A_-$ and
Lemma~\ref{lem:conformal-cap}\ref{it:conformal-cap-axial} applied to
$S\circ\gamma_\beta^q\circ\rho_q$ give
$E_p(\widehat U_{q,R,T}|_{B_-})\le E(\pi-R)$.
If $\widetilde R<\pi$, then $R<R_0$, so the same argument gives
\[
 E_p(\widehat U_{q,R,T}|_{B_+})
 \le E_p(S\circ v_{q,\widetilde R}|_{B_R(q)})
 \le E_p(S\circ v_{q,\widetilde R})\le E(\widetilde R).
\]
If $\widetilde R=\pi$, then $V_{q,R}=D_+=\mathrm{id}$ on $B_+$,
so $\widehat U_{q,R,T}=T$ there. By H\"older's inequality,
$E_p(T)\le E(\pi)$, proving \eqref{eq:family-cap-energy} also at $R=\pi$.

For $R\le R_1$, \eqref{eq:modified-energy} follows from \eqref{eq:cap-sum}.
For $R>R_1$, the right-hand side of \eqref{eq:family-cap-energy} is
at most $E(\pi)+E(\pi-R_1)<E_p(u_2)$ by monotonicity of $E$.
Thus, equality requires $R=\pi/2$ and, by the two conformal comparisons,
$S$ and $A_+$ are isometries. Since $A_+$ fixes $q$, it commutes with
$D_+$, so $T=S\circ A_+$ is an isometry. Taking $S=T$ in
\eqref{eq:modified-map} gives $\widehat U_{q,\pi/2,T}=T\circ u_2^q$.

For $R<\pi$, continuity in the uniform norm follows from
Lemma~\ref{lem:profiles} and \eqref{eq:modified-map}, since $S$ can be
chosen continuously near any given parameter. Near $R=\pi$, the maps
agree with $T$ outside $B_{\pi-R}(-q)$, giving continuity in $L^1(\mu)$.

To prove \eqref{eq:family-concentration}, let $q_j\to q$, $R_j\to R$
and $b_j\to b_\infty\in\Sph^m$. By \eqref{eq:mobius}, $T_{b_j}\to b_\infty$
locally uniformly outside $-b_\infty$. For $R=\pi$, this gives the
desired convergence outside $\{-q,-b_\infty\}$.

Suppose $R<\pi$. Then $B_{\pm,j}$ and $C_j$ have nondegenerate limits.
On either cap, put $P_j=V_{q_j,R_j}\circ D_{\pm,j}^{-1}:C_j\to C_j$.
The map $P_j$ fixes the boundary pointwise and its derivative is
uniformly bounded. Moreover,
\[
 1\pm q_j\cdot P_j(y)\asymp 1\pm q_j\cdot y,\qquad y\in C_j,
\]
for both signs, uniformly in $j$. Indeed, the radial profiles converge
in $C^1$ and the limiting profiles have positive derivative at the pole.
By \eqref{eq:flow-factor}, the conformal factors of $S_j$ at $y$ and
$P_j(y)$ are therefore comparable. Thus, $K_j=S_j\circ P_j\circ S_j^{-1}$
has uniformly bounded derivative and fixes the boundary of
$C'_j=T_{b_j}(C_j)$ pointwise. Joining $y\in C'_j$ to a nearest
boundary point by a minimizing geodesic contained in $C'_j$, we obtain
\[
 \operatorname{dist}(K_j(y),y)\le C\operatorname{dist}(y,\partial C'_j).
\]
Since $D_{\pm,j}$ extend to conformal maps with nondegenerate limits,
$T_{b_j}\circ D_{\pm,j}\to b_\infty$ outside at most two points.
Also, $\operatorname{dist}(b_\infty,\partial C'_j)\to0$, as is seen by
taking a sequence in $\partial C_j$ converging to a point other than
$-b_\infty$. Thus, $\widehat U_{q_j,R_j,T_{b_j}}=K_j\circ T_{b_j}\circ D_{\pm,j}$
converges to $b_\infty$ outside the two exceptional points, irrespective
of which cap contains the point for each $j$. Since $\mu$ is nonatomic,
dominated convergence gives \eqref{eq:family-concentration}.
\end{proof}

\subsection{Balancing}
\begin{lemma}\label{lem:near-balance}
Let $m-1<p<m$, $\mu\in\mathcal M^c(\Sph^m)$, $\mu\gneq0$, and
$\varphi\in L^2(\mu)$. Then there exists a sphere-valued Lipschitz map
$\Psi$ satisfying \eqref{eq:balanced-map}. If $E_p(\Psi)=E_p(u_2)$,
then $\Psi$ coincides with $u_2$ up to domain and target isometries.
\end{lemma}
\begin{proof}
For $x\in\overline{\mathbb B}^{m+1}$, put $R=\pi-(\pi/2)|x|$.
If $x\ne0$, set $q=x/|x|$. For $x=0$, the choice of $q$ is immaterial
since $\widehat U_{q,\pi,T}=T$. For $b\in\mathbb B^{m+1}$, set
\[
 F(x,b)=\left(\int_{\Sph^m}\widehat U_{q,R,T_b}\dd\mu,\,
              \int_{\Sph^m}\varphi\,\widehat U_{q,R,T_b}\dd\mu\right).
\]
Applying Proposition~\ref{prop:test-family} to $\mu$ and $|\varphi|\mu$,
we see that $F$ is continuous. For
$|x|=1$, we have
\begin{equation}\label{eq:modified-reflection}
 F(-x,\rho_x b)=(\rho_x\oplus\rho_x)F(x,b).
\end{equation}
Write $F=(F^{(1)},F^{(2)})$. By \eqref{eq:family-concentration}, there exists
$r_*<1$ such that $b\cdot F^{(1)}(x,b)>0$ for $|b|=r_*$ and all $x$.
Consider the homotopy
\[
 F_t(x,b)=(1-t)F(x,b)+t(b,x)
\]
on the closure of $D=\mathbb B^{m+1}\times\mathbb B^{m+1}_{r_*}$.
Each $F_t$ satisfies \eqref{eq:modified-reflection} on $|x|=1$, since
$\rho_x x=-x$, and none vanishes on $|b|=r_*$.

Suppose that $F$ has no zero in $\overline D$. Then the zeros of the boundary
homotopy lie in a compact subset of $\{|x|=1,\ |b|<r_*,\ 0<t<1\}$.
Since the involution $(x,b,t)\mapsto(-x,\rho_x b,t)$ acts freely there,
the boundary homotopy descends by \eqref{eq:modified-reflection} to a
continuous section of the vector bundle over the quotient with fiber
action $\rho_x\oplus\rho_x$. By smooth approximation and transversality,
we may make this section smooth and transverse to zero near its zero
set, keeping it fixed near $t=0,1$ and $|b|=r_*$. The zeros of the
perturbed boundary homotopy are finite in number and occur in pairs. Thus,
$\deg(F_0,D,0)\equiv\deg(F_1,D,0)\pmod2$ by the degree formula.
This contradicts $\deg(F_0,D,0)=0$ and $\deg(F_1,D,0)=(-1)^{m+1}$.

At a zero of $F$, the map $\Psi=\widehat U_{q,R,T_b}$ satisfies
\eqref{eq:balanced-map} by Proposition~\ref{prop:test-family}, which
also gives the equality statement.
\end{proof}

With Lemma~\ref{lem:near-balance} in place of Lemma~\ref{lem:balance},
the proof in Section~\ref{sec:mainproof} applies verbatim. This completes
the proof of Theorem~\ref{thm:main} for $m-1<p<m$.

\begin{acknowledgements}
The first two authors were supported by NSFC-FWO~W2521103.
The third author was supported by the Natural Sciences and Engineering
Research Council of Canada (NSERC) through the Canada Graduate
Research Scholarship -- Doctoral (CGRS D).

The authors used ChatGPT (GPT-6.2) and ChatGPT (GPT-6.3) to explore
proof strategies and to edit the manuscript. In particular, the models
helped the authors develop and simplify several arguments in
Appendix~\ref{sec:near-conformal}.
The authors take full responsibility for the mathematical content
and the final text of this paper.
\end{acknowledgements}

\bibliographystyle{amsalpha}
\bibliography{second-eigenvalue-sphere}

@article{BizonChmaj,
  author        = {Bizo{\'n}, P. and Chmaj, T.},
  title         = {Harmonic maps between spheres},
  journal       = {Proc. Roy. Soc. London Ser. A},
  volume        = {453},
  number        = {1957},
  year          = {1997},
  pages         = {403--415},
  doi           = {10.1098/rspa.1997.0023},
}

@article{BFM,
  author        = {Breitenlohner, P. and Forg{\'a}cs, P. and Maison, D.},
  title         = {Static spherically symmetric solutions of the {Einstein--Yang--Mills} equations},
  journal       = {Comm. Math. Phys.},
  volume        = {163},
  number        = {1},
  year          = {1994},
  pages         = {141--172},
  doi           = {10.1007/BF02101738},
}

@article{ColboisElSoufi,
  author        = {Colbois, B. and El Soufi, A.},
  title         = {Spectrum of the {Laplacian} with weights},
  journal       = {Ann. Global Anal. Geom.},
  volume        = {55},
  number        = {2},
  year          = {2019},
  pages         = {149--180},
  doi           = {10.1007/s10455-018-9621-5},
}

@article{ElSoufi,
  author        = {El Soufi, A.},
  title         = {Applications harmoniques, immersions minimales et transformations conformes de la sph{\`e}re},
  journal       = {Compositio Math.},
  volume        = {85},
  number        = {3},
  year          = {1993},
  pages         = {281--298},
  url           = {https://www.numdam.org/item/CM_1993__85_3_281_0/},
}

@article{GST1996,
  author        = {Gesztesy, F. and Simon, B. and Teschl, G.},
  title         = {Zeros of the {Wronskian} and renormalized oscillation theory},
  journal       = {Amer. J. Math.},
  volume        = {118},
  number        = {3},
  year          = {1996},
  pages         = {571--594},
  doi           = {10.1353/ajm.1996.0024},
}

@article{GNP,
  author        = {Girouard, A. and Nadirashvili, N. and Polterovich, I.},
  title         = {Maximization of the second positive {Neumann} eigenvalue for planar domains},
  journal       = {J. Differential Geom.},
  volume        = {83},
  number        = {3},
  year          = {2009},
  pages         = {637--661},
  doi           = {10.4310/jdg/1264601037},
}

@article{Hersch,
  author        = {Hersch, J.},
  title         = {Quatre propri{\'e}t{\'e}s isop{\'e}rim{\'e}triques de membranes sph{\'e}riques homog{\`e}nes},
  journal       = {C. R. Acad. Sci. Paris S{\'e}r. A-B},
  volume        = {270},
  year          = {1970},
  pages         = {A1645--A1648},
}

@article{KarpukhinStern,
  author        = {Karpukhin, M. and Stern, D.},
  title         = {Min-max harmonic maps and a new characterization of conformal eigenvalues},
  journal       = {J. Eur. Math. Soc. (JEMS)},
  volume        = {26},
  number        = {11},
  year          = {2024},
  pages         = {4071--4129},
  doi           = {10.4171/JEMS/1401},
}

@article{Kim,
  author        = {Kim, H. N.},
  title         = {Maximization of the second {Laplacian} eigenvalue on the sphere},
  journal       = {Proc. Amer. Math. Soc.},
  volume        = {150},
  number        = {8},
  year          = {2022},
  pages         = {3501--3512},
  doi           = {10.1090/proc/15908},
}

@article{Laugesen,
  author        = {Laugesen, R. S.},
  title         = {Well-posedness of {Hersch--Szeg{\H{o}}}'s center of mass by hyperbolic energy minimization},
  journal       = {Ann. Math. Qu{\'e}bec},
  volume        = {45},
  number        = {2},
  year          = {2021},
  pages         = {363--390},
  doi           = {10.1007/s40316-020-00151-5},
}

@article{Nadirashvili,
  author        = {Nadirashvili, N.},
  title         = {Isoperimetric inequality for the second eigenvalue of a sphere},
  journal       = {J. Differential Geom.},
  volume        = {61},
  number        = {2},
  year          = {2002},
  pages         = {335--340},
  doi           = {10.4310/jdg/1090351388},
}

@article{Petrides,
  author        = {Petrides, R.},
  title         = {Maximization of the second conformal eigenvalue of spheres},
  journal       = {Proc. Amer. Math. Soc.},
  volume        = {142},
  number        = {7},
  year          = {2014},
  pages         = {2385--2394},
  doi           = {10.1090/S0002-9939-2014-12095-8},
}

@misc{Vinokurov,
  author        = {Vinokurov, D.},
  title         = {Maximizing higher eigenvalues in dimensions three and above},
  year          = {2026},
  howpublished  = {Preprint, arXiv:2506.09328v3},
  eprint        = {2506.09328v3},
  archiveprefix = {arXiv},
  url           = {https://arxiv.org/abs/2506.09328v3},
}

@article{KNPP,
  author        = {Karpukhin, M. and Nadirashvili, N. and Penskoi, A. V. and Polterovich, I.},
  title         = {An isoperimetric inequality for {Laplace} eigenvalues on the sphere},
  journal       = {J. Differential Geom.},
  volume        = {118},
  number        = {2},
  year          = {2021},
  pages         = {313--333},
  doi           = {10.4310/jdg/1622743142},
}

@article{KarpukhinSternHigher,
  author        = {Karpukhin, M. and Stern, D.},
  title         = {Existence of harmonic maps and eigenvalue optimization in higher dimensions},
  journal       = {Invent. Math.},
  volume        = {236},
  number        = {2},
  year          = {2024},
  pages         = {713--778},
  doi           = {10.1007/s00222-024-01247-3},
}

@incollection{GrigoryanNetrusovYau,
  author        = {Grigor'yan, A. and Netrusov, Y. and Yau, S.-T.},
  title         = {Eigenvalues of elliptic operators and geometric applications},
  booktitle     = {Surveys in differential geometry. {Vol. IX}},
  series        = {Surv. Differ. Geom.},
  volume        = {9},
  publisher     = {Int. Press},
  address       = {Somerville, MA},
  year          = {2004},
  pages         = {147--217},
  doi           = {10.4310/SDG.2004.v9.n1.a5},
}

@article{GrigoryanNadirashviliSire,
  author        = {Grigor'yan, A. and Nadirashvili, N. and Sire, Y.},
  title         = {A lower bound for the number of negative eigenvalues of {Schr{\"o}dinger} operators},
  journal       = {J. Differential Geom.},
  volume        = {102},
  number        = {3},
  year          = {2016},
  pages         = {395--408},
  doi           = {10.4310/jdg/1456754014},
}

@article{Kokarev,
  author        = {Kokarev, G.},
  title         = {Variational aspects of {Laplace} eigenvalues on {Riemannian} surfaces},
  journal       = {Adv. Math.},
  volume        = {258},
  year          = {2014},
  pages         = {191--239},
  doi           = {10.1016/j.aim.2014.03.006},
}

@article{GirouardLagace,
  author        = {Girouard, A. and Lagac{\'e}, J.},
  title         = {Large {Steklov} eigenvalues via homogenisation on manifolds},
  journal       = {Invent. Math.},
  volume        = {226},
  number        = {3},
  year          = {2021},
  pages         = {1011--1056},
  doi           = {10.1007/s00222-021-01058-w},
}

@article{GirouardKarpukhinLagace,
  author        = {Girouard, A. and Karpukhin, M. and Lagac{\'e}, J.},
  title         = {Continuity of eigenvalues and shape optimisation for {Laplace} and {Steklov} problems},
  journal       = {Geom. Funct. Anal.},
  volume        = {31},
  number        = {3},
  year          = {2021},
  pages         = {513--561},
  doi           = {10.1007/s00039-021-00573-5},
}

@article{ElSoufiIlias,
  author        = {El Soufi, A. and Ilias, S.},
  title         = {Immersions minimales, premi{\`e}re valeur propre du {Laplacien} et volume conforme},
  journal       = {Math. Ann.},
  volume        = {275},
  number        = {2},
  year          = {1986},
  pages         = {257--267},
  doi           = {10.1007/BF01458460},
}

@article{ElSoufiIlias2008,
  author        = {El Soufi, A. and Ilias, S.},
  title         = {Laplacian eigenvalue functionals and metric deformations on compact manifolds},
  journal       = {J. Geom. Phys.},
  volume        = {58},
  number        = {1},
  year          = {2008},
  pages         = {89--104},
  doi           = {10.1016/j.geomphys.2007.09.008},
}

@article{KarpukhinMetras,
  author        = {Karpukhin, M. and M{\'e}tras, A.},
  title         = {Laplace and {Steklov} extremal metrics via {$n$}-harmonic maps},
  journal       = {J. Geom. Anal.},
  volume        = {32},
  number        = {5},
  year          = {2022},
  pages         = {Paper No. 154},
  doi           = {10.1007/s12220-022-00891-6},
}

@misc{VinokurovFirstVariation,
  author        = {Vinokurov, D.},
  title         = {Eigenvalue optimization via a first-variation formula},
  year          = {2026},
  howpublished  = {Preprint, arXiv:2606.31869},
  eprint        = {2606.31869},
  archiveprefix = {arXiv},
  url           = {https://arxiv.org/abs/2606.31869},
}

@article{BizonThreeSpheres,
  author        = {Bizo{\'n}, P.},
  title         = {Harmonic maps between three-spheres},
  journal       = {Proc. Roy. Soc. London Ser. A},
  volume        = {451},
  number        = {1943},
  year          = {1995},
  pages         = {779--793},
  url           = {https://arxiv.org/abs/hep-th/9407140},
}

@misc{ChenLiuYang,
  author        = {Chen, D. and Liu, H. and Yang, C.},
  title         = {Isoperimetric bounds for the weighted {Neumann} and {Steklov} eigenvalues in dimensions three through six},
  year          = {2026},
  howpublished  = {Preprint, arXiv:2609.33555},
  eprint        = {2609.33555},
  archiveprefix = {arXiv},
  url           = {https://arxiv.org/abs/2609.33555},
}

@article{BrandingSiffert,
  author        = {Branding, V. and Siffert, A.},
  title         = {On {$p$}-harmonic self-maps of spheres},
  journal       = {Calc. Var. Partial Differential Equations},
  volume        = {62},
  number        = {4},
  year          = {2023},
  pages         = {Paper No. 139},
  doi           = {10.1007/s00526-023-02481-y},
}

@article{CorletteWald,
  author        = {Corlette, K. and Wald, R. M.},
  title         = {Morse theory and infinite families of harmonic maps between spheres},
  journal       = {Comm. Math. Phys.},
  volume        = {215},
  number        = {3},
  year          = {2001},
  pages         = {591--608},
  doi           = {10.1007/PL00005545},
}

@article{VinokurovPHarm,
  author        = {Vinokurov, D.},
  title         = {Eigenvalue optimization in higher dimensions and {$p$}-harmonic maps},
  journal       = {Geom. Funct. Anal.},
  volume        = {36},
  number        = {4},
  year          = {2026},
  pages         = {1244--1293},
  doi           = {10.1007/s00039-026-00751-3},
}

\vspace{20pt}
\begingroup
\footnotesize
\setlength{\parindent}{0pt}
\setlength{\parskip}{0pt}
\textsc{Department of Mathematical Sciences, Tsinghua University, Beijing 100084, P.~R.~China.}\par
\medskip
\begin{tabular}{@{}p{8.4em}@{}l@{}}
\textit{Daguang Chen} & \texttt{dgchen@tsinghua.edu.cn}\\
\textit{Hao Liu} & \texttt{hao-liu25@mails.tsinghua.edu.cn}\\
\end{tabular}\par
\bigskip
\textsc{Département de mathématiques et de statistique, Université de Montréal, Pavillon André-Aisenstadt,
PO Box 6128, Centre-ville Station, Montréal QC H3C 3J7, Canada.}\par
\medskip
\begin{tabular}{@{}p{8.4em}@{}l@{}}
\textit{Denis Vinokurov} & \texttt{denis.vinokurov@umontreal.ca}
\end{tabular}\par
\endgroup

\end{document}